\documentclass[11pt]{article}
\usepackage[a4paper,margin=25mm]{geometry}
\usepackage{amsmath,amssymb,amsthm,mathtools}
\usepackage[T1]{fontenc}
\usepackage{lmodern}
\usepackage[hidelinks]{hyperref}
\usepackage{listings}
\hypersetup{colorlinks=true,urlcolor=blue,citecolor=blue,linkcolor=blue}
\newtheorem{theorem}{Theorem}[section]
\newtheorem{lemma}[theorem]{Lemma}
\newtheorem{corollary}[theorem]{Corollary}
\newtheorem{definition}[theorem]{Definition}
\newtheorem{proposition}[theorem]{Proposition}
\newtheorem{remark}[theorem]{Remark}
\newcommand{\Rm}{\mathring R}

\newcommand{\Lie}{\mathcal L}
\newcommand{\Ncal}{\mathcal N}
\newcommand{\Bcal}{\mathcal B}
\DeclareMathOperator{\im}{Im}
\newcommand{\ip}[2]{\langle #1,#2\rangle}
\newcommand{\Mbar}{\overline M}
\newcommand{\Q}{\mathcal Q}

\newcommand{\cZ}{\mathcal Z}
\newcommand{\eps}{\varepsilon}
\newcommand{\R}{\mathbb R}
\newcommand{\Sph}{\mathbb S}
\newcommand{\dV}{\,dV}
\newcommand{\norm}[1]{\left\lVert #1\right\rVert}
\newcommand{\abs}[1]{\left\lvert #1\right\rvert}
\DeclareMathOperator{\Vol}{Vol}
\DeclareMathOperator{\Ric}{Ric}
\DeclareMathOperator{\Ein}{Ein}
\DeclareMathOperator{\supp}{supp}
\DeclareMathOperator{\tr}{tr}

\title{Unbounded Second Betti Numbers of Conformally Compact Einstein Manifolds with Uniformly Positive Yamabe Constants at Conformal Infinity}
\author{Gang Li\thanks{Research supported by the National Natural
Science Foundation of China (No.~11701326) and the Shandong
Provincial Natural Science Foundation (No.~ZR2026MS0006).}}
\date{}

\begin{document}

\maketitle
\begin{abstract}
In this paper we show that there exists $Y>0$, such that there exist four-dimensional conformally compact Einstein manifolds $(M^4,g)$ with arbitrarily large second Betti numbers, while the Yamabe constants of their conformal infinities $(S^3,[\hat{g}])$ satisfy $Y(S^3,[\hat{g}])>Y$, by using the gluing construction of Mazzeo and Pacard in \cite{MP} based on the AdS-Taub-Bolt family.
\end{abstract}

\section{Introduction}

Let $M^{n+1}$ be the interior of a smooth compact manifold $\overline{M}$ with boundary $X=\partial \overline{M}$. A complete Riemannian metric $g$ on $M$ is called {\it conformally compact} if $\bar{g}=\rho^2g$ extends to a $C^2$ metric on $\overline{M}$, where the smooth defining function $\rho$ on $\overline{M}$ is positive in $M$, vanishes on $\partial M$ and $d\rho\neq 0$ on $\partial M$. Moreover, a conformally compact metric $g$ on $M$ is called {\it conformally compact Einstein} (CCE), also known as a Poincar$\acute{\text{e}}$-Einstein metric, if it satisfies the Einstein equation
\begin{align*}
\text{Ric}_g=-ng.
\end{align*}
Let $\hat{g}=\bar{g}\big|_{TX}$. We call the conformal class $(X,[\hat{g}])$ the conformal infinity of the CCE manifold $(M,g)$. Understanding the correspondence between CCE manifolds and their conformal infinity has been a significant topic in both mathematics and theoretical physics, since the introduction of AdS/CFT by Maldacena \cite{Mald1,Mald2} and Witten \cite{Witten}.

There have been a series of works \cite{GL,Biquard,MP,Lee,Anderson,CG1,CG2,CGQ,CGJQ} addressing the existence of CCE fillings with prescribed conformal infinity. Recently, the existence of equivariant CCE fillings of Yamabe-positive conformal structures on $S^3$ has been used to establish Schoen's conjecture that the Yamabe invariant of a spherical space form $S^3/\Gamma$ is attained by the round metric, based on the result in \cite{LQS}, see \cite{Loren} and \cite{MWYZ}.

Concerning the topology of the CCE fillings, when the conformal infinity is $(S^{n},[\hat{g}])$ ($n\geq3$) with non-negative Yamabe constant, the CCE manifold is simply connected, see \cite{WY} and \cite{CaiG}. On the other hand, in \cite{LQS} it was shown that when $Y(S^{n},[\hat{g}])$ is sufficiently close to that of the round metric on $S^{n}$, then the CCE filling $(M,g)$ is negatively curved and hence by the Cartan--Hadamard theorem, $M$ is diffeomorphic to $\mathbb{R}^{n+1}$. In this paper, we will use the gluing construction in Mazzeo and Pacard's work \cite{MP} to show the following main theorem:
\begin{theorem}\label{thm_main}
Let $Y_0>0$ be the Yamabe constant of the round sphere of dimension $3$. There exists a positive constant $Y\in(0,Y_0)$ such that for any $N\in \mathbb{N}$, there exists a conformally compact Einstein manifold $(M^4,g)$ whose conformal infinity is $(S^3,[\hat{g}])$ with Yamabe constant $Y(S^3,[\hat{g}])>Y$, and the second Betti number of $M$ satisfies $b_2(M)\geq N$.
\end{theorem}
The constant $Y$ in Theorem \ref{thm_main} can be chosen to be any positive number less than
\begin{align}\label{inequn_superYC}
\bar{Y}=\displaystyle\max_{0<E\leq \frac{2-\sqrt{3}}{3}}\{Y(S^3,[\hat{h}_E])\},
 \end{align}
 where $\hat{h}_{E}=E \sigma_3^2+(d\theta^2+\sin^2\theta\,d\phi^2)$ is a Berger metric on $S^3$ with $0<E\leq \frac{2-\sqrt{3}}{3}$, so that $(S^3,[\hat{h}_E])$ arises as the conformal infinity of an AdS-Taub-Bolt metric (see the proof of Theorem \ref{thm_main} in Section \ref{section3}). Notice that as $\varepsilon\searrow0$,
 \begin{align*}
 0<Y(S^3,[\hat{h}_E])\leq R_{\hat{h}_{E}}\text{Vol}(\hat{h}_{E})^{\frac{2}{3}}=(2-\frac{E}{2})(16\pi^2\sqrt{E})^{\frac{2}{3}}\longrightarrow0.
 \end{align*}
\begin{remark}
In fact, by Theorem \ref{thm:main4}, any smooth CCE metric with its conformal infinity $(\mathbb{S}^3,[\hat{g}])$ satisfying $Y(\mathbb{S}^3,[\hat{g}])\geq0$ is weakly non-degenerate. Hence, using the proof of Theorem \ref{thm_main}, and replacing the nondegeneracy condition on the CCE metric in the argument by the weak nondegeneracy condition, by Lemma \ref{lem:weak-nondegeneracy-boundary-sum} instead of Remark \ref{remarkc2}, we have that if there exists a conformal class $[\hat{g}]$ on $\mathbb{S}^3$  with $\hat{g}$ smooth on $\mathbb{S}^3$, $Y(\mathbb{S}^3,[\hat{g}])>0$ and a CCE filling $(M_0,g_0)$ such that the second Betti number $b_2(M_0)\geq1$, then for any $N\in\mathbb{N}$ and any $\epsilon>0$ small, there exist a conformal class $[\hat{h}]$ on $\mathbb{S}^3$ with $Y(\mathbb{S}^3,[\hat{h}])>Y(\mathbb{S}^3,[\hat{g}])-\epsilon$ and its CCE filling $(M^4,g)$, such that the second Betti number of $\overline{M}=M\bigcup \partial M$ with $\partial M=\mathbb{S}^3$ satisfies $b_2(\overline{M})>N$.
\end{remark}
The strategy of the proof of Theorem \ref{thm_main} is to apply Mazzeo and Pacard's gluing construction iteratively to copies of CCE manifolds whose conformal infinity is $(S^3,[\hat{g}])$ with positive Yamabe constant. To that end, the proof of Theorem \ref{thm_main} relies on a refined analysis of the conformal infinity of the resulting CCE metric under the gluing of two CCE metrics near points on their conformal boundaries with positive Yamabe constant.

For $i=1,\,2$, let $(M_i,g_i)$ be a conformally compact Einstein manifold with its conformal infinity $(\partial M_i,[\hat{g}_i])$ having positive Yamabe constant, and let $p_i\in \partial M_i$. Choose $\hat{g}_i\in [\hat{g}_i]$ with its geodesic defining function $\rho_i$. The small half-ball $B_{\varepsilon,i}^+$ touching the boundary $\partial M_i$ is an $\varepsilon$-neighborhood of $p_i$ in $(\overline{M_i},\rho_i^2g_i)$. In \cite{MP}, Mazzeo and Pacard glued along the boundary by removing small half-balls $B_{\varepsilon,1}^+$ and $B_{\varepsilon,2}^+$, yielding a perturbed CCE metric $g_{\varepsilon}$ on $M_1\#_bM_2$, provided that both $(M_1,g_1)$ and $(M_2,g_2)$ are weakly non-degenerate. Moreover, they showed that as $\varepsilon\to 0$, the restriction of $g_{\varepsilon}$ to $M_{\varepsilon,i}^+=M_i-B_{\varepsilon,i}^+$ converges to $g_i$, the restriction of $\rho_i^2g_{\varepsilon}$ to $\partial M_i- ( B_{\varepsilon,i}^+\bigcap \partial M_i)$ converges to $\rho_i^2g_i$, and the Yamabe constant of the resulting conformal infinity $Y(\partial (M_1\#_b M_2),[\hat{g}_{\varepsilon}])$ is positive for $\varepsilon>0$ small.

In the following theorem we show the lower bound of the Yamabe constant of the conformal infinity of the CCE manifold $(M_1\#_bM_2, g_{\varepsilon})$ arising from the boundary connected sum construction of Mazzeo and Pacard.
\begin{theorem}\label{thm:main2}
Let $(M_i,g_i)$ be a weakly nondegenerate (see Definition \ref{defn_wd}) conformally compact Einstein manifold with its conformal infinity $(X_i=\partial M_i,\,[\hat{g}_i])$, for $i=1,\,2$. Assume that $Y(X_i,\,[\hat{g}_i])>0$ for $i=1,\,2$. For each sufficiently small $\varepsilon>0$, let $g_{\varepsilon}$ be the conformally compact Einstein metric on the boundary connected sum $M_1\#_b M_2$ constructed in \cite{MP}, with its conformal infinity $(X, [\hat{g}_{\varepsilon}])$, where $X=X_1\# X_2$. Then the Yamabe constant of the corresponding conformal infinity satisfies
\begin{align}\label{eq:main-lower}
Y(X,[\hat{g}_{\varepsilon}])\geq \min\{Y(X_1,[\hat{g}_1]),\,Y(X_2,\,[\hat{g}_2])\}-o(1),
\end{align}
where $o(1)\to0$ as $\varepsilon\to0$.
\end{theorem}
We remark that if $g_1$ and $g_2$ are nondegenerate (or weakly nondegenerate), then for $\varepsilon>0$ small, $g_{\varepsilon}$ in Theorem \ref{thm:main2} is also nondegenerate (or weakly nondegenerate) (see Remark \ref{remarkc2} and Lemma \ref{lem:weak-nondegeneracy-boundary-sum}). This observation allows us to repeat Mazzeo and Pacard's gluing construction finitely many times using copies of (weakly) nondegenerate CCE manifolds.

Next, we seek nondegenerate CCE manifolds $(M^4,g)$, with $b_2(M)>0$ and having conformal infinity with positive Yamabe constant in the AdS-Taub-Bolt family.

Let $d\Omega^2=d\theta^2+\sin^2\theta\,d\phi^2$ be the unit round metric on $\mathbb{S}^2$, and for $s>2$, we define
\begin{equation}\label{parameters}
 n_s=N_s^2=\frac{s-2}{6(s^2-1)}\,\,\text{with}\,\,N_s>0,\quad
 r_b=sN_s,\quad
 M_s=\frac{m_s}{N_s}
   =\frac{s^4+4s^3-6s^2+12s-3}{12(s^2-1)}.
\end{equation}
With $\psi$ of period $4\pi$, the AdS-Taub-Bolt metric is
\begin{equation}\label{metric}
 g_s=\frac{dr^2}{A_s(r)}+4N_s^2A_s(r)\sigma_3^2
             +(r^2-N_s^2)d\Omega^2,\qquad r\ge sN_s,
\end{equation}
where
\begin{equation}\label{Ar}
 A_s(r)=\frac{r^4+(1-6N_s^2)r^2-2m_sr+N_s^2-3N_s^4}
                  {r^2-N_s^2},\qquad
 \sigma_3=d\psi+\cos\theta\,d\phi.
\end{equation}
For a fiber coordinate $\tau=\psi/2$ of period $2\pi$, the connection is
\begin{equation}\label{halfconnection}
 \eta=d\tau+\tfrac12\cos\theta\,d\phi,\qquad \sigma_3=2\eta,
 \qquad 4N_s^2 A_s\sigma_3^2=16N_s^2A_s\eta^2.
\end{equation}
These expressions are local bundle-coordinate formulas, with the usual
Hopf transition functions. The half in $\eta$ is essential:
$\int_{S^2}d\eta/(2\pi)=-1$. With this orientation the disk bundle
has Euler number $-1$. Orientation reversal has no effect on our analysis.
For the Cartan calculation use also
\[
 \sigma_1=-\sin\psi\,d\theta+\cos\psi\sin\theta\,d\phi,\qquad
 \sigma_2=\cos\psi\,d\theta+\sin\psi\sin\theta\,d\phi.
\]
On the principal Hopf bundle these satisfy
$\sigma_1^2+\sigma_2^2=d\Omega^2$ and
$d\sigma_1=\sigma_2\wedge\sigma_3$, with cyclic permutations. Notice that when $s=s_*=2+\sqrt{3}$, $N_s^2$ attains the maximum $\frac{2-\sqrt{3}}{12}$.

Notice that for $s>2$, we have $0<4N_s^2\leq \frac{2-\sqrt{3}}{3}$. The scalar curvature $R_{\hat{g}_s}$ of the Berger representation $\hat{g}_s=4N_s^2\sigma_3^2+d\Omega^2$ of the conformal infinity of $g_s$ is positive. Indeed, $R_{\hat{g}_s}=2-2N_s^2>0$, for $s>2$. Hence, $Y(\mathbb{S}^3,[\hat{g}_s])>0$ for $s>2$.

To compare conventions, put $x=r/N_s$, $E_s=4n_s$, and
$F_s(x)=4(x^2-1)A_s(N_sx)$. Then the same metric is (see \cite{Anderson})
\begin{equation}\label{EFmetric}
 E_s\left\{\frac{x^2-1}{F_s(x)}dx^2+
  \frac{F_s(x)}{x^2-1}
       (d\tau+\tfrac12\cos\theta\,d\phi)^2
       +\frac{x^2-1}{4}d\Omega^2\right\}.
\end{equation}
\begin{theorem}\label{localtheorem}
For the AdS-Taub-Bolt family, the metric $g_{20}$ is nondegenerate,  and the set
\[
 \cZ=\{s\in(2,\infty):\ker_{L^2(g_s)}L_s\ne0\}
\]
is a relatively closed discrete subset of $(2,\infty)$. Moreover, $s_*=2+\sqrt{3}\in \cZ$, so there exists $\varepsilon>0$ such that $g_s$ is nondegenerate whenever $0<|s-s_*|<\varepsilon$.
\end{theorem}

The proof establishes discreteness on the entire parameter interval by combining analytic dependence with invertibility at $s=20$. No endpoint hypothesis is required.


Notice that the proof of Theorem \ref{thm_main} requires only the case of nondegenerate CCE metrics of Theorem \ref{thm:main2} and Theorem \ref{localtheorem}, so for that purpose we need not introduce the notion of a weakly nondegenerate CCE metric. We conclude by obtaining a criterion for the weak nondegeneracy of CCE metrics, as a generalization of Proposition 8.4 in \cite{MWYZ}, which may prove useful later on.

\begin{theorem}\label{thm:main4}
Let $(M^4,g)$ be a smooth conformally compact Einstein manifold, and $(\partial M,\,[\hat{g}])$ its connected conformal infinity. If the Yamabe constant satisfies $Y(\partial M,\,[\hat{g}])\geq0$, then $g$ is weakly nondegenerate. Equivalently, every
\(L^2(g)\) solution of \(L\kappa=0\) with \(|\kappa|_g=o(x^3)\)
vanishes.
\end{theorem}

Here is the organization of the paper. In the preliminaries, we list the well-known properties of the CCE manifolds and definitions of nondegeneracy of the CCE metrics, and the brief description and main consequences of the boundary gluing construction by Mazzeo and Pacard. In Section \ref{section3}, we give the proof of Theorem \ref{thm_main}, based on Theorem \ref{thm:main2} and Theorem \ref{localtheorem}. In Section \ref{sec:yamabe-maskit}, we give a lower bound on the Yamabe constant of the conformal infinity under Maskit gluing, which proves Theorem \ref{thm:main2}. In Section \ref{sec:atb-nondegeneracy}, we provide a detailed discussion on the nondegeneracy of the AdS-Taub-Bolt family, and prove Theorem \ref{localtheorem}. Finally in Section \ref{sec:weak-nondegeneracy}, we show that every smooth $4$-dimensional CCE manifold $(M,g)$ whose conformal infinity is connected and of nonnegative Yamabe constant is weakly nondegenerate, and prove Theorem \ref{thm:main4}.

{\bf AI Usage Statement.} The idea of using iterated gluing in the sense of \cite{MP} to construct CCE manifolds with arbitrarily large second Betti number and uniform positive lower bound of the Yamabe constant of the conformal infinity occurred to the author several years ago. However, it's difficult to check the nondegeneracy of a given CCE metric. In October 2026, we tried hard with the aid of ChatGPT-5.6 and finally obtained the nondegeneracy of certain AdS-Taub-Bolt metrics. Then with the assistance of ChatGPT-6, we arrived at the final version of the proof of Theorem \ref{localtheorem}. After we saw the paper \cite{MWYZ}, we realized the weak nondegeneracy holds for more general CCE manifolds of dimension four, so with the help of ChatGPT-6 we obtained Theorem \ref{thm:main4} and decided to include it in this paper. We wrote up this paper with the help of ChatGPT-6. We take full responsibility for this article.

\section{Preliminaries}\label{sect_PreL}

\begin{definition}
Let $(M^{n+1},g)$ be a conformally compact Einstein manifold of dimension $n+1\geq4$, with its conformal infinity $(X=\partial M,[\hat{g}])$. If there exists a smooth defining function $\rho$ on $\overline{M}=M\bigcup\partial M$ such that $\bar{g}=\rho^2g$ is in $C^k(\overline{M})$ (or $C^{k,\alpha}(\overline{M})$) with $k\geq2$ and $0<\alpha<1$, then we say $g$ is conformally compact Einstein of class $C^k$ or $C^{k,\alpha}$, respectively.
\end{definition}
By \cite{Graham}, for each $\hat{g}\in [\hat{g}]$, there exists a unique defining function $\rho$ in a neighborhood $U$ of $\partial M$ such that $|d\rho|_{\rho^2g}=1$ in $U$ and $\hat{g}=\rho^2g\big|_{\partial M}$. We call such a defining function $\rho$ a {\it geodesic defining function}.

The following topological result was obtained by Witten and Yau when one component $N$ of the conformal infinity satisfies $Y(N,[\hat{g}])>0$, and by Cai and Galloway when $Y(N,[\hat{g}])\geq0$.
\begin{theorem}
For a conformally compact Einstein manifold $(M^{n+1},g)$ with $n\geq3$, if a component $X_0$ of the conformal infinity $(\partial M,[\hat{g}])$ has non-negative Yamabe constant, then $\partial M=X_0$, and the natural map $i_*:\,\pi_1(X_0)\to \pi_1(\overline{M})$ is onto. If in addition, $M$ is orientable, then
$H_n(\overline M,\mathbb Z)=0$.
\end{theorem}

We now state the regularity result in \cite{CDLS} for dimension four:
\begin{theorem}\label{atb:regularity}
Let $(M^4,g)$ be a conformally compact Einstein manifold of class $C^2$ with its conformal infinity $(\partial M,[\hat{g}])$. If $\hat{g}$ is smooth on $\partial M$, then for any
$0<\alpha<1$, there exists a $C^{1,\alpha}$ collar
diffeomorphism $\Phi:U\to\Phi(U)\subset\overline{M}$, where $U$ is a neighborhood of $\partial M$, with $\Phi|_{\partial M}=\mathrm{Id}$ and $\Phi$
smooth in the interior, such that the geodesic
defining function $\rho$ associated with $\Phi^*g$
and $\hat{g}$ is smooth in $U$, and $\Phi^*g$
has the expansion
\begin{align}
\Phi^*g=\rho^{-2}\bar{g}=\rho^{-2}(d\rho^2+\hat{g}+\sum_{j=2}^{k}\rho^jg^{(j)}+o(1)\rho^{k}),
\end{align}
for any $k\in \mathbb{N}$ with $o(1)\to 0$ as $\rho\to0$, where $\bar{g}$ is smooth in $U$, and $g^{(j)}$ is a smooth symmetric $2$-tensor on $\partial M$ for any $j$.
\end{theorem}
Diffeomorphism invariance renders the Einstein equations non-elliptic. This is treated by imposing the Bianchi gauge (see \cite{Biquard}). Let $\delta_g$ be the divergence operator acting on symmetric $2$-tensors,
\begin{align}
(\delta_g h)_j=-\nabla^ih_{ij}.
\end{align}
For a $1$-form $\alpha$, define the symmetrized covariant derivative
\begin{align}
((\delta_g)^*\alpha)_{ij}=\frac{1}{2}(\nabla_i\alpha_j+\nabla_j\alpha_i).
\end{align}
For a small perturbation $\tilde{g}=g+k$ of the metric $g$, define
\begin{align}
B_g(\tilde{g})=\delta_g \tilde{g}+ \frac{1}{2}d(\text{tr}_g\tilde{g})=\delta_g k+ \frac{1}{2}d(\text{tr}_gk).
\end{align}
Then the system
\begin{align*}
\text{Ric}(\tilde{g})+n\tilde{g}=0,\,\,B_g(\tilde{g})=0
\end{align*}
is elliptic and reduced to the equation
\begin{align*}
N_g(k):=\text{Ric}(g+k)+n(g+k)+(\delta_{g+k})^*B_g(k)=0.
\end{align*}
Here is the linearization of $2N_g$ at $k=0$:
\begin{align*}
L_gk=\nabla_g^*\nabla_gk-2\mathring{R}_gk=(\nabla_g^*\nabla_gk)_{ij}-2R_{ipjq}k^{pq}.
\end{align*}
\begin{definition} (see \cite{GL}\cite{Biquard}\cite{MP})
A conformally compact Einstein metric $g$ is called nondegenerate if the nullspace of $L_g$ on $L^2\,S_0^2(M,dV_g)=\rho^{\frac{n}{2}}L_b^2S_0^2(M)$ is trivial.
\end{definition}
Let $(M,g)$ be a conformally compact Einstein manifold and $x$ a geodesic defining function. Let $\bar{g}=x^2g$. By \cite{Graham}, there exists $x_0>0$ such that the flow lines of $\nabla^{\bar{g}}x$ determine a product structure $[0,x_0)\times\partial M$ near $\partial M$, and we denote $\pi$ the projection onto the factor $\partial M$. We choose a smooth cutoff function $\chi(x)\geq0$ with $\chi(x)=1$ for $x\leq \frac{x_0}{2}$, while $\chi(x)=0$ for $x\geq x_0$. Define the extension map
\begin{align*}
e:\,C^{2,\alpha}S^2(\partial M)\rightarrow \Lambda_0^{2,\alpha}S_0^2(M)
\end{align*}
such that $e(\eta)=\frac{\chi(x)\pi^*(\eta)}{x^2}$. We now give the definition of the weakly nondegenerate conformally compact Einstein metric:
\begin{definition}\label{defn_wd} (see \cite{MP})
 The conformally compact metric $g$ is called weakly nondegenerate if for every nontrivial element $k$ in the nullspace of $L_g$ on $L^2S_0^2(M,dV_g)$, there exists a trace-free tensor $\eta\in C^{2,\alpha}S^2(\partial M)$ such that
\begin{align}
\lim_{c\to0}\int_{\partial M_c}(<\nabla^g_Ne(\eta),k>_g-<e(\eta),\nabla^g_Nk>_g)\rho^{-n}dV_{h(c)}\neq0,
\end{align}
where $M_c=\{\rho\geq c\}$, $N=\rho\partial_\rho$ is the inward unit normal to $\partial M_c$, and $dV_{h(c)}$ is the induced volume form of $\bar{g}=x^2g$ on $\partial M_c$.
\end{definition}
Notice that a nondegenerate CCE metric $g$ is weakly nondegenerate. For polyhomogeneous compactifications, the indicial-root analysis in
\cite[Proposition~5, (18),(19), and Definition 4, Section~2.2]{MP} gives an
expansion whose leading tangential term is $x^n\kappa_{(3)}$, with
$\kappa_{(3)}$ trace-free. In this setting weak nondegeneracy is
equivalent to $\kappa_{(3)}\not\equiv0$ for every nonzero
$\kappa\in\mathcal K_g$, the \(L^2\) kernel of \(L_g\); equivalently, the leading-coefficient map
$\kappa\mapsto\kappa_{(3)}$ is injective.

Recall that $S_0^2(M)$ denotes the symmetric square of the $0$-cotangent bundle. Elements of the $L^2$ kernel are subsequently shown to be trace-free and divergence-free. The leading-coefficient description is used
only under the stated polyhomogeneity hypothesis; it is not inferred
from polyhomogeneity alone, but from the indicial-root and regularity
results cited above.

Mazzeo and Pacard \cite{MP} obtained the following boundary connected sum theorem for CCE metrics.
\begin{theorem}\label{thm_MPglm}
Let $(M_i^{n+1},g_i)$ be a weakly nondegenerate conformally compact Einstein manifold of dimension $n+1$, with $n\geq\,3$, with its conformal infinity $(X_i=\partial M_i,[\hat{g}_i])$, for $i=1,\,2$. Then the manifold $M=M_1\#_bM_2$ (obtained by removing small half-balls and identifying the resulting annuli) carries a family of conformally compact Einstein metrics $g_{\varepsilon}$ (with conformal infinity $(X\,=\,X_1\#X_2,[\hat{g}_{\varepsilon}])$) such that the restriction of $g_{\varepsilon}$ to $M_i-B_{i,+}$ converges to $g_i$, and the restriction of $\rho^2g_{\varepsilon}$ to $X_i-(B_{i,+}\bigcap X_i)$ converges to $\rho_i^2g_i$. The convergence is polynomial in $\varepsilon$. Moreover, $Y(X,[\hat{g}_{\varepsilon}])>0$ for $\varepsilon>0$ small, provided that $Y(X_i,[\hat{g}_i])>0$ for $i=1,\,2$.
\end{theorem}
\begin{remark}\label{remarkc2}
If both $g_1$ and $g_2$ in Theorem \ref{thm_MPglm} are nondegenerate,  Proposition 11 and the smallness of the correction in Section 5 in \cite{MP} give invertibility of the exact linearization on the weighted space for $\varepsilon>0$ small and hence, Proposition 5 in \cite{MP} implies that its $L^2$ kernel is trivial and $g_{\varepsilon}$ is nondegenerate. A similar conclusion holds for the weakly nondegenerate case. We recall the following lemma and include a proof for completeness.
\end{remark}

\begin{lemma}
\label{lem:weak-nondegeneracy-boundary-sum}
Let \((M_i^{n+1},g_i)\), \(i=1,2\), be weakly nondegenerate
Poincar\'e--Einstein manifolds in the smooth or polyhomogeneous setting
of \cite[Theorem~1]{MP}, with \(n\geq 2\). For every sufficiently small
\(\varepsilon>0\), the Mazzeo--Pacard construction gives a
Poincar\'e--Einstein metric on \(M_1\#_b M_2\) that is weakly
nondegenerate.
\end{lemma}

\begin{proof}
Write \(\mathcal E(g)=\operatorname{Ric}(g)+ng\) and
\(L_g=2(D\mathcal E_g+\delta_g^*B_g)\), as in \cite[(6)--(7)]{MP}.
Fix \(0<\mu<\min\{1,n/2\}\), and let \(X_\varepsilon,Y_\varepsilon\)
be the spaces \((\rho w_\varepsilon)^\mu\Lambda_0^{j,\alpha}S_0^2\)
of \cite[Section~4]{MP}, with \(j=2,0\), respectively.

\smallskip
\noindent\emph{Surjectivity at the glued metric.}
Set \(K_i=\ker_{L^2(g_i)}L_{g_i}\).
Choose spaces \(S_i\) of trace-free boundary variations supported away
from the gluing points, with collar extensions \(e_i\), so that
\((\eta_i,\kappa_i)\mapsto
\int_{M_i}\langle L_{g_i}e_i(\eta_i),\kappa_i\rangle\,dV_{g_i}\)
identifies \(S_i\) with \(K_i^*\)
\cite[Proposition~6 and its cutoff argument]{MP}.
The variations can be chosen smooth by approximation in this pairing
and trace-free projection.
Choose compactly supported interior pairings \(Q_i\) restricting to
isomorphisms \(K_i\to\mathbb R^{\dim K_i}\) by cutting off a basis of
\(K_i\) on a large compact set. Put \(S=S_1\oplus S_2\),
\(m=\dim S\), and transport the pairings to \(Q_\varepsilon\).

Write \(b_\varepsilon(\eta)=b_\varepsilon+e_\varepsilon(\eta)\) for the
approximate metric with the prescribed boundary variation.
The moving Bianchi gauge equation and its augmented derivative at
the origin are
\begin{align*}
 F_\varepsilon(\eta,u)
   &=\mathcal E(b_\varepsilon(\eta)+u)
     +\delta_{b_\varepsilon(\eta)+u}^* B_{b_\varepsilon(\eta)}u,\\
 A_\varepsilon(\eta,u)
   &=\bigl(\tfrac12L_{b_\varepsilon}u+P_\varepsilon\eta,,
              Q_\varepsilon u\bigr),\\
 P_\varepsilon\eta&=D\mathcal E_{b_\varepsilon}e_\varepsilon(\eta).
\end{align*}
The Einstein defect of the varied background is \(O(x_i^2)\) on the
fixed collars, also after differentiation in \(\eta\), since the
first normal derivative of the compactified tangential metric vanishes
there. Thus \(P_\varepsilon:S\to Y_\varepsilon\) is uniformly bounded.
The map \(A_\varepsilon:S\oplus X_\varepsilon\to
Y_\varepsilon\oplus\mathbb R^m\) has index zero by
\cite[Proposition~4]{MP} and the equal finite-dimensional additions.

If unit inputs have images tending to zero along \(\varepsilon\to0\),
take a subsequence with boundary parameter limit \(\eta\) and local limits
\(u_i\) on the summands. Then
\[
 \tfrac12 L_{g_i}u_i+D\mathcal E_{g_i}e_i(\eta_i)=0,
 \qquad Q_i u_i=0.
\]
The weight gives \(O(x_i^\mu)\) decay of \(u_i\) and its first scaled
derivatives. Pairing with \(\kappa_i\in K_i\) kills the term
\(L_{g_i}u_i\) by Green's formula, using the \(O(x_i^n)\) kernel
decay in \cite[Proposition~5]{MP}. We also use the standard fact that
every \(L^2\)-nullvector of \(L_{g_i}\) is transverse-traceless.
Indeed, the trace equation and the linearized contracted Bianchi
identity give
\[
 ((\nabla^{g_i})^*\nabla^{g_i}+2n)\tr_{g_i}\kappa_i=0,
 \qquad
 ((\nabla^{g_i})^*\nabla^{g_i}+n)B_{g_i}\kappa_i=0,
\]
and \(L^2\) cutoff integration by parts implies
\[
 \tr_{g_i}\kappa_i=B_{g_i}\kappa_i=0.
\]
Hence \(\delta_{g_i}\kappa_i=0\). Since
\(B_{g_i}e_i(\eta_i)=O(x_i)\), the pairing with
\(D\mathcal E_{g_i}e_i(\eta_i)\) is half the boundary pairing. Hence \(\eta_i=0\); Proposition~5 then gives \(u_i\in K_i\),
and \(Q_i u_i=0\) gives \(u_i=0\). It follows that
\(L_{b_\varepsilon}u\to0\) in \(Y_\varepsilon\). Weighted Schauder
estimates give points where \((\rho w_\varepsilon)^{-\mu}|u|\) is
bounded below. These points must escape toward the boundary or the neck.
The hyperbolic rescalings
of \cite[proof of Proposition~11, cases (ii)--(vi)]{MP} exclude this
for \(0<\mu<n/2\). Thus \(A_\varepsilon^{-1}\) is uniformly bounded.

Take the small solution \(z_\varepsilon=(\eta_\varepsilon,u_\varepsilon)\)
from \cite[Proposition~12 and Section~5]{MP}. Its norm is
\(O(\varepsilon^{2-\mu})\). The fixed-collar defect estimate and the
weighted product estimates give
\[
 \|D(F_\varepsilon,Q_\varepsilon u)(z_\varepsilon)-A_\varepsilon\|
 \leq C\|z_\varepsilon\|.
\]
Hence the augmented derivative is invertible by a Neumann series, and
\(DF_\varepsilon(z_\varepsilon)\) is onto \(Y_\varepsilon\).

\smallskip
\noindent\emph{Kernel decay and the boundary pairing.}
Fix \(\varepsilon\), write \(b=b_\varepsilon(\eta_\varepsilon)\) and
\(g=b+u_\varepsilon\), and let \(\kappa\in\ker_{L^2(g)}L_g\).
Use a background collar in which
\(x^2b=dx^2+h_0+O(x)\) in scaled \(C^{2,\alpha}\), where
\(h_0=x^2g|_{T\partial M_\varepsilon}\).
Extend \(h=x^{-2}(dx^2+h_0)\) to the interior. The coefficients of
\(L_h-L_g\) are \(O(x^\mu)\) in scaled \(C^{0,\alpha}\), since
\(g-b\in X_\varepsilon\). The comparison operator
\(L_h=\Delta_{L,h}+2n\) has indicial radius \(n/2\) and an exterior
\(L^2\) estimate \cite[Lemmas~7.5 and 7.13]{Lee}.
Local elliptic estimates give \(\kappa\in H^2(h)\).
Apply the Sobolev estimate of \cite[Lemma~6.4(a)]{Lee} to
\(L_h\kappa=(L_h-L_g)\kappa\) to obtain
\(\kappa\in x^sH^2(h)\) for \(0<s<\mu\).
Scaled interior estimates for \(L_g\) give the same positive
H\"older weight, and iteration of \cite[Lemma~6.4(b)]{Lee}
within the H\"older weight interval \((0,n)\) gives
\[
 |\kappa|_g+|\nabla^g\kappa|_g=O(x^{n-\sigma})
 \qquad\text{for every }0<\sigma<\mu.
\]
As above, every \(L^2\)-nullvector of \(L_g\) is transverse-traceless;
hence
\[
   \operatorname{tr}_g\kappa=0,
   \qquad
   B_g\kappa=\delta_g\kappa=0.
\]

At the exact solution, \(B_b u_\varepsilon=0\)
\cite[Proposition~1]{MP}.
For \(\dot z=(\dot\eta,\dot u)\) put
\(v=e_\varepsilon(\dot\eta)+\dot u\). Then
\[
 DF_\varepsilon(z_\varepsilon)\dot z
   = D\mathcal E_g(v)+\delta_g^*\dot\beta,\qquad
 \dot\beta=D\bigl(B^{b_\varepsilon(\eta)}u\bigr)_{z_\varepsilon}\dot z
   =O(x^\mu).
\]
In the background collar, \(x^2v\) is tangential at the boundary because
the collar variation preserves the boundary normal of the summand
and \(x^2u_\varepsilon\) and \(x^2\dot u\) vanish there. Write its
boundary value as \(\eta_0+fh_0\), with \(\eta_0\) trace-free.
If \(e(\eta_0)\) is its trace-free collar extension and
\(V=-\tfrac12 fx\partial_x\) is cut off in the collar, then
\(x^2\mathcal L_Vg|_{x=0}=fh_0\). Consequently
\(v=e(\eta_0)+\mathcal L_Vg+r\), with
\(|r|_g+|\nabla^g r|_g=O(x^\mu)\).
On tangential trace-free extensions the leading terms of both
\(B_g\) and \(L_g\) vanish, the latter by the indicial equation at
weight zero \cite[Proposition~3]{MP}. Thus
\(B_ge(\eta_0)\) and \(L_ge(\eta_0)\) are \(O(x^\mu)\).
On \(\{x\geq a\}\), Green's formula, \(\delta_g\kappa=0\), and
\(D\mathcal E_g(\mathcal L_Vg)=0\) leave only the boundary pairing.
The error fluxes are \(O(a^{\mu-\sigma})\), since the area is
\(O(a^{-n})\). Letting \(a\downarrow0\) gives
\[
 \int_{M_\varepsilon}\langle DF_\varepsilon(z_\varepsilon)\dot z,\kappa
                         \rangle_g\,dV_g
  =\tfrac12\int_{M_\varepsilon}\langle L_g e(\eta_0),\kappa\rangle_g\,dV_g.
\]

To identify the right-hand side with \cite[(17)--(18)]{MP}, use
the geodesic collar of the boundary-regular glued metric for the same
representative \(h_0\). In the smooth or polyhomogeneous setting of
the construction \cite[Section~5]{MP}, the change of collars is
\(C^{1,\gamma}\) for some \(\gamma>0\). The defining functions have
ratio one at the boundary, and the inward normals agree there
because \(x^2g=x^2b\) at \(x=0\). Hence the extension \(e_g(\eta_0)\)
in \cite[(14)]{MP} differs from \(e(\eta_0)\) by a tensor
\(q=O(x^\gamma)\) in the metric norm. Both pairings converge absolutely
since \(L_ge=O(x^\mu)\) and
\(L_ge_g=O(t)\) for the geodesic defining function \(t\asymp x\),
by the same indicial equation. For a cutoff \(\psi_a\) equal to
zero on \(x\leq a\) and one on \(x\geq 2a\), formal self-adjointness
and \(L_g\kappa=0\) give
\[
 \int_{M_\varepsilon}\langle L_g q,\psi_a\kappa\rangle_g\,dV_g
  =\int_{M_\varepsilon}\langle q,[L_g,\psi_a]\kappa\rangle_g\,dV_g
  =O(a^{\gamma-\sigma}).
\]
Here the commutator is supported in \(a\leq x\leq 2a\) and its
coefficients in the scaled frame are uniformly bounded. Taking
\(\sigma<\min\{\mu,\gamma\}\) shows that the two extensions give
the same pairing.

Finally, if \(\kappa\ne0\), choose \(0\leq\chi\in
C_c^\infty(M_\varepsilon^\circ)\) with
\(\int\chi|\kappa|_g^2\,dV_g>0\).
Surjectivity gives \(DF_\varepsilon(z_\varepsilon)\dot z=\chi\kappa\).
The resulting \(\eta_0\) has nonzero Green pairing with \(\kappa\),
as required by \cite[Definition~4]{MP}.

In the smooth/polyhomogeneous setting, the same decay conclusion also follows from Proposition 5 in \cite{MP}.
\end{proof}

Now we give more details about Mazzeo and Pacard's construction in \cite{MP}.

Let $(M_i^{n+1},g_i)$ be a weakly nondegenerate conformally compact Einstein manifold of dimension $n+1\geq4$ with its conformal infinity $(X_i=\partial M_i,[\hat{g}_i])$, for $i=1,\,2$. We fix a smooth metric $\hat{g}_i\in[\hat{g}_i]$, and let $x_i$ be the corresponding geodesic defining function, for $i=1,\,2$. Then we have the orthogonal decomposition
\begin{align*}
\bar{g}_i=x_i^2g_i=dx_i^2+h_i(x_i)=dx_i^2+\hat{g}_i+g_i^{(2)}x_i^2+O(x_i^3)
 \end{align*}
for $x_i\geq0$ small, with $h_i(0)=\hat{g}_i$. We pick up a point $p_i\in X_i$, let $y_i$ be the normal coordinates near $p_i$ on $X_i$ under the metric $\hat{g}_i$. We choose the boundary normal coordinates in a small neighborhood $U_i$ of $y_i$ on $\overline{M}_i$ as $w_i=(x_i(q),y_i(\tilde{q}))$ for $q\in U_i$, where $\tilde{q}$ is the projection of $q$ to $X_i=\partial M_i$ along the integral curve of $\frac{\partial}{\partial x_i}$.

\begin{description}

\item[Topological gluing and inversion.] Denote $B_{r,i}^+=\{|w_i|\leq r\}$. For $\varepsilon>0$ small, let $A_{\varepsilon,i}$ denote the annuli $\{\frac{\varepsilon}{2}\leq |w_i|\leq 2\varepsilon\}$, for $i=1,\,2$. Later, we also use the notation $w=(x,y)$ and $w'=(x',y')$ instead of $w_1$ and $w_2$. Identifying the annuli by the inversion mapping
\begin{align}
w_2=I_{\varepsilon}(w_1)=\frac{\varepsilon^2w_1}{|w_1|^2},
\end{align}
 we obtain the smooth manifold with boundary
 \begin{align}
 M_{\varepsilon}=M_1\#_b M_2:=(M_1-B_{\frac{\varepsilon}{2},1}^+)\bigcup_{I_{\varepsilon}}(M_2-B_{\frac{\varepsilon}{2},2}^+).
 \end{align}
 Let $r=|y|$ and $r'=|y'|$. Thus, in normal
coordinates $y$ centered at the gluing points, the boundary inversion is
\begin{equation}\label{eq:inversion}
 y'=I_\eps(y)=\frac{\eps^2y}{\abs y^2},\qquad
 r'=\frac{\eps^2}{r}.
\end{equation}
Define the dilation $R_{\varepsilon}:\,w\to \varepsilon w$ (also, $R_{\varepsilon}:\,w'\to \varepsilon w'$).
After rescaling
$w=\eps W$, the gluing annulus becomes the fixed annulus
$1/2\leq |W|\leq2$ and the inversion becomes $I:\,W\mapsto W/|W|^2$. The metrics $g_{i,\varepsilon}=R_{\varepsilon}^*(g_i)$ are the rescaled pullbacks of $g_i$.

\item[Approximate interior metric.] In the rescaled annulus, MP paste
the two pulled-back metrics by a cutoff:
\begin{align*}
g_\eps^{\mathrm{app}}=\chi g_{1,\eps}
+(1-\chi)I^*g_{2,\eps},
\end{align*}
with $\chi=0$ for $|W|\leq1/2$
and $\chi=1$ for $|W|\geq2$. This is a conformally compact
approximate solution, not an Einstein metric. Its Einstein defect is
supported in the gluing annulus and is of the order established in
\cite[Proposition~10]{MP}.

\item[Approximate boundary representative.] Taking the boundary
trace of the compactified approximate metric gives a representative
$\widetilde h_\eps$ of the approximate conformal infinity. In the
unrescaled boundary coordinates it is the cutoff-pasted metric
\begin{equation}\label{eq:MP-boundary-dictionary}
 \widetilde h_\eps=
 \chi_\eps h_1+(1-\chi_\eps)
 \frac{r^4}{\eps^4}I_\eps^*h_2,
 \qquad \chi_\eps(r)=\chi(r/\eps),
\end{equation}
where $\chi$ is zero on $[0,1/2]$ and one on $[2,\infty)$.
The factor $r^4/\eps^4$ is the boundary limit of
$x^2/(x')^2$, where $x'=\eps^2x/(x^2+r^2)$ is the transformed
bulk defining coordinate. Thus this factor is forced by the change of
compactification; it is not an additional arbitrary conformal
rescaling. Formula \eqref{eq:actual-boundary} below is exactly this
boundary formula.

\item[Finite-dimensional boundary deformation and exact Einstein
correction.] In the weakly nondegenerate case, the authors first choose
finite-dimensional spaces $S_j$ of trace-free boundary tensors and
extend each boundary parameter $\eta^{(j)}\in S_j$ into the filling
by the extension operator in \cite[(14)]{MP}. This gives deformed
background metrics $g_{j,\eta^{(j)}}$ which agree with $g_j$
near the gluing point. They can therefore be glued by the same
cutoff construction, producing an approximate family
$g_{\eps,\eta}^{\mathrm{app}}$. The exact solution has the form
\[
 g_\eps^{\mathrm{PE}}=
 g_{\eps,\eta_\eps}^{\mathrm{app}}+
 k_\eps^{\mathrm{bulk}},
 \qquad
 \operatorname{Ric}(g_\eps^{\mathrm{PE}})=-n g_\eps^{\mathrm{PE}}.
\]
In the nondegenerate case $S_j=\{0\}$ and $\eta_\eps=0$; in the
weakly nondegenerate case the finite-dimensional variables restore
surjectivity, while the remaining bulk equation is solved on a
complement of the small-eigenvalue space. These are the roles of MP
Propositions~11 and~12 and the contraction argument in Section~5.

\item[Exact boundary representative.] The boundary
representatives are written as $h_\eps=\widetilde h_\eps+q_\eps$ in
\cite[Section~6]{MP}. Here $q_\eps$ is the boundary value of the finite-dimensional
parameter $\eta_\eps$ used to form $g_{\eps,\boldsymbol\eta_\eps}^{\mathrm{app}}$;
it is zero in the nondegenerate case and belongs to the chosen
finite-dimensional space $S=S_1\oplus S_2$ of trace-free boundary
variations in the weakly nondegenerate case. By the support-localization argument following
Proposition~6 in
\cite{MP}, the spaces $S_j$ can be chosen to vanish in a fixed
neighborhood of $p_j$. Consequently $q_\eps$ is supported in fixed
cores $K_j$, away from the neck. The bulk correction
$k_\eps^{\mathrm{bulk}}$ and the boundary correction $q_\eps$
are related through the boundary value problem, but they are not the
same tensor and must not be denoted by the same symbol.
\end{description}

The notation used below follows this dictionary: $\Gamma_\eps$
is a cylindrical representative of $[\widetilde h_\eps]$;
$G_{\eps,\delta}$ is an auxiliary exact-product comparison metric;
and $h_\eps$ represents the conformal infinity of the exact metric
$g_\eps^{\mathrm{PE}}$. The auxiliary metric is not produced by the
Einstein equation and is not asserted to be the boundary metric of an
Einstein filling.

\section{The proof of Theorem \ref{thm_main}}\label{section3}
We fix a number $Y\in(0,\bar{Y})$, where $\bar{Y}$ is defined in $(\ref{inequn_superYC})$. Then by Theorem \ref{localtheorem}, there exists $s>2$ such that the AdS-Taub-Bolt manifold $(M, g_s)$ is nondegenerate, and the Yamabe constant of its conformal infinity satisfies $C_0:=Y(\mathbb{S}^3,[\hat{g}_s])>Y$. Here we use the continuity of the Yamabe constant with respect to the $C^2$ topology on the space of Riemannian metrics.

Now fix any $N\in \mathbb{N}$. By Theorem \ref{thm_MPglm}, Remark \ref{remarkc2} and Theorem \ref{thm:main2}, we obtain the boundary connected sum $M_1=M\#_bM$ of two copies of the AdS-Taub-Bolt manifold $(M, g_s)$, on which there exists a nondegenerate smooth CCE metric $h_1$, whose conformal infinity $(\mathbb{S}^3,[\hat{h}_1])$ satisfies $Y(\mathbb{S}^3,[\hat{h}_1])>C_0-\frac{1}{2}(C_0-Y)$. Then again, we apply Theorem \ref{thm_MPglm}, Remark \ref{remarkc2} and Theorem \ref{thm:main2} to the boundary connected sum $M_2=M_1\#_bM$, and obtain a nondegenerate smooth CCE metric $h_2$ on $M_2$, whose conformal infinity $(\mathbb{S}^3,[\hat{h}_2])$ satisfies $Y(\mathbb{S}^3,[\hat{h}_2])>C_0-(\frac{1}{2}+\frac{1}{4})(C_0-Y)$. We repeat this construction $N+1$ times, continuing to glue a new copy of $(M,g_s)$ at infinity to the nondegenerate CCE manifold $(M_i,\,h_i)$, and obtain a nondegenerate CCE manifold $(M_{i+1},h_{i+1})$ such that the Yamabe constant of its conformal infinity $(\mathbb{S}^3,[\hat{h}_{i+1}])$ satisfies
\begin{align*}
Y(\mathbb{S}^3,[\hat{h}_{i+1}])\geq C_0-(\sum_{j=1}^{N+1}\frac{1}{2^j})\,(C_0-Y)>Y,
\end{align*}
for any $1\leq i\leq N$. Hence, $(M_{N+1},h_{N+1})$ is a nondegenerate CCE manifold. Also, its conformal infinity $(\mathbb{S}^3,[\hat{h}_{N+1}])$ satisfies
\begin{align*}
Y(\mathbb{S}^3,[\hat{h}_{N+1}])>Y.
\end{align*}
Moreover, the second Betti number of $\overline{M}_{N+1}$ satisfies $b_2(\overline{M}_{N+1})=(N+2)b_2(\overline{M})=N+2$. This completes the proof of Theorem \ref{thm_main}.

\section{A lower bound for the Yamabe constant of conformal infinity under Maskit gluing}\label{sec:yamabe-maskit}

The boundary connected-sum construction of Mazzeo and Pacard
\cite{MP} produces Poincar\'e--Einstein metrics by joining two conformally
compact Einstein manifolds near points of their conformal boundaries.
Their Theorems~1 and~2 establish existence and preservation of positive
Yamabe type under the stated weak nondegeneracy hypotheses. The purpose of this section is to give a quantitative lower bound for
the Yamabe constant along the resulting family of conformal infinities.

We write $Y(X,[h])$ for the Yamabe constant of a specified conformal
class on a closed manifold $X$, and $c(g)$ for the conformal infinity
of a conformally compact metric $g$. The boundary dimension is denoted
by $n$, so the Einstein fillings have dimension $n+1$. We first fix the
geometric and analytic terminology used in the main theorem.

\subsection{The Yamabe functional and the boundary neck}\label{sec:geometry}

\subsubsection{Conventions and conformal covariance}

Set
\begin{equation}\label{eq:exponents}
 a_n=\frac{4(n-1)}{n-2},\qquad
 p=\frac{2n}{n-2},\qquad q=\frac2p=\frac{n-2}{n}\in(0,1).
\end{equation}
For a smooth metric $h$ on a closed $n$-manifold $X$, let
\begin{equation}\label{eq:functional}
 \begin{split}
 E_h(u)&=\int_X\bigl(a_n\abs{du}_h^2+R_hu^2\bigr)\dV_h,\\
 Q_h(u)&=\frac{E_h(u)}{\norm{u}_{L^p(h)}^2},\qquad
 Y(X,[h])=\inf_{0\ne u\in C^\infty(X)}Q_h(u).
 \end{split}
\end{equation}
The same infimum is obtained in $W^{1,2}(X)$, and nonnegative test
functions suffice. We use $\Delta_h=\operatorname{div}_h\nabla$ and
$\mathcal{L}_h=-a_n\Delta_h+R_h$.

If $\widehat h=\theta^{4/(n-2)}h$ for a positive smooth function
$\theta$, conformal covariance gives
\begin{equation}\label{eq:covariance}
 \mathcal{L}_{\widehat h}u=\theta^{-(n+2)/(n-2)}\mathcal{L}_h(\theta u),\qquad
 dV_{\widehat h}=\theta^p\,dV_h.
\end{equation}
Thus, on a closed manifold or for compactly supported functions,
\begin{equation}\label{eq:energy-covariance}
 E_{\widehat h}(u)=E_h(\theta u),\qquad
 \norm{u}_{L^p(\widehat h)}=\norm{\theta u}_{L^p(h)}.
\end{equation}
Whenever a conformal factor is singular at a removed point, we apply
these identities only to functions compactly supported away from that
point.

\subsubsection{Normal coordinates and inversion}

Shrink the fixed coordinate balls as necessary. With
$e=\sum_{i=1}^n dy_i^2$, normal coordinates give
\begin{equation}\label{eq:normal}
 h_j=e+\kappa_j,\qquad
 \abs{\kappa_j}_e\leq Cr^2,\quad
 \abs{\partial\kappa_j}_e\leq Cr,\quad
 \abs{\partial^2\kappa_j}_e\leq C.
\end{equation}
These are the boundary estimates underlying
\cite[Section~3, equations~(23)--(26)]{MP}. Introduce
\begin{equation}\label{eq:cylinder}
 t=-\log r,\qquad
 \gamma_0=r^{-2}e=dt^2+g_{\Sph^{n-1}},\qquad
 \gamma_j=r^{-2}h_j,
\end{equation}
where $g_{\Sph^{n-1}}$ is the unit round metric. Cylindrical unit
derivatives are combinations of $r\partial_{y_i}$ with bounded
coefficients. Applying up to two such derivatives to the relative
metric error gives
\begin{equation}\label{eq:cylindrical-normal}
 \sum_{\ell=0}^2
 \abs{\nabla_{\gamma_0}^{\ell}(\gamma_j-\gamma_0)}_{\gamma_0}
 \leq Cr^2.
\end{equation}

Choose a smooth function $\chi:[0,\infty)\to[0,1]$ equal to zero
on $[0,1/2]$ and to one on $[2,\infty)$, and write
$\chi_\eps(r)=\chi(r/\eps)$. In the overlap chart, the boundary
representative obtained from the first defining coordinate is
\begin{equation}\label{eq:actual-boundary}
 b_\eps=\chi_\eps h_1+
        (1-\chi_\eps)\frac{r^4}{\eps^4}I_\eps^*h_2.
\end{equation}
For completeness, the bulk inversion sends the defining coordinate to
$x'=\eps^2x/(x^2+r^2)$. Hence
$x^2/(x')^2\to r^4/\eps^4$ at the boundary, which explains the
factor in \eqref{eq:actual-boundary}; compare the calculation following
equation~(29) in \cite[Section~3]{MP}.

Multiplication by $r^{-2}$ turns this expression into
\begin{equation}\label{eq:Gamma-overlap}
 \Gamma_\eps=\chi_\eps\gamma_1+
                  (1-\chi_\eps)I_\eps^*\gamma_2.
\end{equation}
Indeed, \eqref{eq:inversion} implies
\[
 r^{-2}\frac{r^4}{\eps^4}I_\eps^*h_2
     =I_\eps^*((r')^{-2}h_2),\qquad
 I_\eps^*\gamma_0=\gamma_0.
\]
On $\eps/2\leq r\leq2\eps$, both $r$ and $r'$ are of order
$\eps$, and all cylindrical derivatives of $\chi_\eps$ through
order two are uniformly bounded. It follows that
\begin{equation}\label{eq:seam-error}
 \sum_{\ell=0}^2
 \abs{\nabla_{\gamma_0}^{\ell}(\Gamma_\eps-\gamma_0)}_{\gamma_0}
 \leq C\eps^2
\end{equation}
on the overlap. This estimate controls the scalar curvature as well
as the metric itself.

\subsection{Local flattening and the cylindrical comparison metric}
\label{sec:comparison}

Fix an auxiliary radius $\delta$ such that
\begin{equation}\label{eq:scales}
 4\eps<\delta<r_*/4.
\end{equation}
This scale will be used only to construct a comparison metric; it
does not modify the original Poincar\'e--Einstein gluing. Let
$\zeta:[0,\infty)\to[0,1]$ be smooth, zero on $[0,1]$, and one
on $[2,\infty)$. In the coordinate ball define
\begin{equation}\label{eq:flatten}
 h_{j,\delta}=e+\zeta(r/\delta)(h_j-e),
\end{equation}
and set $h_{j,\delta}=h_j$ elsewhere. Thus $h_{j,\delta}$ is
Euclidean for $r\leq\delta$ and agrees with $h_j$ for
$r\geq2\delta$.

\begin{lemma}[Quantitative flattening]\label{lem:flatten}
Let $(X_j^n,h_j)$, $j=1,2$, be fixed smooth closed Riemannian
manifolds of common dimension $n\geq3$. Fix points $p_j\in X_j$,
normal coordinate balls $B_{2r_*}(p_j)$, and a smooth cutoff
$\zeta:[0,\infty)\to[0,1]$ which is zero on $[0,1]$ and one on
$[2,\infty)$. With $e=\sum_i dy_i^2$ and $r=\abs y$ in each chart,
define $h_{j,\delta}=e+\zeta(r/\delta)(h_j-e)$ in that chart and
$h_{j,\delta}=h_j$ elsewhere. Set $Y_j=Y(X_j,[h_j])$.
There exist $C>0$ and $0<\delta_0<r_*/4$, depending only on these
fixed metrics, charts, and the cutoff, such that for both $j=1,2$
and every $0<\delta<\delta_0$,
\begin{equation}\label{eq:flatten-yamabe}
 \abs{Y(X_j,[h_{j,\delta}])-Y_j}\leq C\delta^2.
\end{equation}
\end{lemma}

\begin{proof}
Suppress the index $j$, and put $b_\delta=h_\delta-h$.
Differentiating \eqref{eq:flatten} and using \eqref{eq:normal} yields
\begin{equation}\label{eq:flatten-derivatives}
 \supp b_\delta\subset\overline B_{2\delta},\qquad
 \abs{b_\delta}=\abs{(1-\zeta(\frac{r}{\delta}))(e-h)}\leq C\delta^2,\quad
 \abs{\partial b_\delta}\leq C\delta,\quad
 \abs{\partial^2 b_\delta}\leq C.
\end{equation}
In particular, the second derivatives need not tend to zero. Uniform
ellipticity and the coordinate formula for scalar curvature nevertheless
give
\[
 \abs{R_{h_\delta}}+\abs{R_h}\leq C\,\,\text{in}\,B_{2\delta},\qquad
 R_{h_\delta}=R_h\quad\text{outside }B_{2\delta}.
\]
Consequently,
\begin{equation}\label{eq:curvature-Ln2}
 \norm{R_{h_\delta}-R_h}_{L^{n/2}(h)}
 \leq C\Vol_h(B_{2\delta})^{2/n}\leq C\delta^2.
\end{equation}
The inverse metrics and volume forms differ by $O(\delta^2)$.
H\"older's inequality, with exponents $n/2$ and $n/(n-2)$,
therefore implies
\begin{align}
 \abs{E_{h_\delta}(u)-E_h(u)}
 &\leq C\delta^2\left(\int_X\abs{du}_h^2\dV_h
                          +\norm{u}_{L^p(h)}^2\right),
                          \label{eq:flatten-energy}\\
 \norm{u}_{L^p(h_\delta)}^2
 &=\bigl(1+O(\delta^2)\bigr)\norm{u}_{L^p(h)}^2.
                          \label{eq:flatten-mass}
\end{align}
For example, the main curvature error is bounded by
\[
 \int_X\abs{R_{h_\delta}-R_h}u^2\dV_h
 \leq\norm{R_{h_\delta}-R_h}_{L^{n/2}(h)}
             \norm{u}_{L^p(h)}^2.
\]

To apply these estimates variationally, observe that the volumes and
scalar curvatures of $h_\delta$ are uniformly bounded. Thus
\begin{equation}\label{eq:flatten-coercivity}
 E_{h_\delta}(u)\geq
 a_n\int_X\abs{du}_{h_\delta}^2\dV_{h_\delta}
       -C\norm{u}_{L^p(h_\delta)}^2.
\end{equation}
A fixed test function gives a uniform upper bound for the Yamabe
constants, and \eqref{eq:flatten-coercivity} gives a uniform lower
bound. Normalized near minimizers for either $h$ or $h_\delta$
therefore have uniformly bounded Dirichlet energy. Apply
\eqref{eq:flatten-energy}--\eqref{eq:flatten-mass} to near minimizers
for $h$ and then for $h_\delta$. The two resulting inequalities prove
\eqref{eq:flatten-yamabe}.
\end{proof}

The smallness in this lemma comes from the zeroth-order metric error
and the $L^{n/2}$ curvature error. Ordinary $C^2$ convergence of
$h_{j,\delta}$ to $h_j$ is neither available nor needed.

\subsubsection{Punctures and exact cylindrical ends}

Choose fixed positive smooth functions $f_j$ on $X_j\setminus\{p_j\}$
such that $f_j=r^{-1}$ for $r\leq r_*$ and $f_j=1$ outside
$B_{2r_*}(p_j)$. Set
\begin{equation}\label{eq:ends}
 \gamma_{j,\delta}=f_j^2h_{j,\delta},\qquad
 \theta_j=f_j^{(n-2)/2},\qquad
 Y_{j,\delta}=Y(X_j,[h_{j,\delta}]).
\end{equation}
For $r\leq\delta$, the metric $\gamma_{j,\delta}$ is exactly
$dt^2+g_{\Sph^{n-1}}$.

\begin{lemma}[Removal of a point]\label{lem:puncture}
Let $n\geq3$, let $\delta>0$, and let
$(X_j^n,h_{j,\delta})$ be a smooth closed Riemannian manifold with
a point $p_j$ having a Euclidean coordinate neighborhood, with
coordinates $y$ centered at $p_j$ and $r=\abs y$, containing
$\{r\leq\delta\}$. Let $f_j$ be any positive smooth function on
$X_j\setminus\{p_j\}$ which equals $r^{-1}$ near $p_j$. Set
\[
 \gamma_{j,\delta}=f_j^2h_{j,\delta},\qquad
 Y_{j,\delta}=Y(X_j,[h_{j,\delta}]),\qquad
 p=\frac{2n}{n-2},\quad q=\frac{n-2}{n}.
\]
Then the compactly supported Yamabe constant satisfies
\begin{equation}\label{eq:puncture}
 \inf_{0\ne v\in C_c^\infty(X_j\setminus\{p_j\})}
                  Q_{\gamma_{j,\delta}}(v)=Y_{j,\delta}.
\end{equation}
In particular,
\begin{equation}\label{eq:side-energy}
 E_{\gamma_{j,\delta}}(v)\geq
       Y_{j,\delta}\left(\int\abs v^p\dV_{\gamma_{j,\delta}}\right)^q
\end{equation}
for every $v\in C_c^\infty(X_j\setminus\{p_j\})$, including
$v=0$ in the energy inequality.
\end{lemma}

\begin{proof}
By \eqref{eq:energy-covariance},
\[
 E_{\gamma_{j,\delta}}(v)=E_{h_{j,\delta}}(\theta_jv),\qquad
 \norm{v}_{L^p(\gamma_{j,\delta})}
       =\norm{\theta_jv}_{L^p(h_{j,\delta})}.
\]
The left side of \eqref{eq:puncture} is therefore at least
$Y_{j,\delta}$. Conversely, let $w$ be a fixed smooth test function
on $X_j$, and choose $\rho_s$ equal to zero for $r\leq s$ and
to one for $r\geq2s$, with $\abs{d\rho_s}\leq C/s$.
For fixed $\delta$ and $s\to0$,
\[
 \int\abs{d\rho_s}_{h_{j,\delta}}^2\dV_{h_{j,\delta}}
       \leq Cs^{n-2}\longrightarrow0.
\]
Since $n\geq3$, it follows that $\rho_sw\to w$ in $W^{1,2}$
and $L^p$. Apply conformal covariance to
$v_s=\theta_j^{-1}\rho_sw$, let $s\to0$, and then minimize over
$w$. This proves the reverse inequality.
\end{proof}

Remove $\{r<\frac{\eps}{2}\}$ from each cylindrical end and identify the
neck by \eqref{eq:inversion}. Since the metrics are exact
products near those spheres, the result is a smooth metric
$G_{\eps,\delta}$ on $X_\eps$. It contains the exact neck $\mathcal{C}_L=\{\frac{\varepsilon}{2}\leq r\leq 2\varepsilon\}\bigcup\{2\varepsilon\leq r\leq \delta\}\bigcup\{2\varepsilon\leq r'\leq \delta\}$. We extend $r=\frac{\varepsilon^2}{r'}$ to $\{2\varepsilon\leq r'\leq \delta\}$, and denote $t=\log(\frac{\delta}{r})$. Hence,
\begin{equation}\label{eq:neck}
 \mathcal C_L=\Sph^{n-1}\times[0,L],\qquad
 G_{\eps,\delta}|_{\mathcal C_L}=g_{\Sph^{n-1}}+dt^2,
 \qquad L=2\log\frac\delta\eps.
\end{equation}
Each side contributes a segment of length $\log(\delta/\eps)$.
The metric $G_{\eps,\delta}$ is an auxiliary comparison metric;
its conformal class need not be the approximate boundary class.

\subsubsection{Uniform geometry away from fixed compact cores}

The derivative bounds in \eqref{eq:cylindrical-normal} remain uniform
after insertion of the flattening cutoff. In particular,
\begin{equation}\label{eq:collar-curvature}
 R_{\gamma_{j,\delta}}=(n-1)(n-2)+O(r^2),\qquad r\leq r_*.
\end{equation}
The full curvature tensor is uniformly bounded, including on
$\delta\leq r\leq2\delta$. After reducing $r_*$ once more, we have
\begin{equation}\label{eq:positive-collar}
 R_{G_{\eps,\delta}}\geq
 c_0:=\tfrac12(n-1)(n-2)>0
 \quad\text{on }X_\eps\setminus K,
 \qquad K=K_1\sqcup K_2.
\end{equation}
On $K$, the metrics are fixed, the volume is bounded, and the scalar
curvature is bounded below by a fixed negative constant.

\subsection{Uniform energy control and metric stability}\label{sec:stability}

The length and volume of the cylindrical region diverge as the neck
degenerates. The next estimate avoids any dependence on that volume.

\begin{lemma}[Uniform bound for near minimizers]\label{lem:uniform}
Let $n\geq3$ and let $(X_\lambda^n,G_\lambda)$ be a family of smooth
closed Riemannian manifolds. Suppose each $X_\lambda$ contains a
compact domain $K_\lambda$ with nonempty interior and that fixed
constants $V_0,c_0>0$ and $C_0\geq0$ satisfy
\[
 \Vol_{G_\lambda}(K_\lambda)\leq V_0,\qquad
 R_{G_\lambda}\geq-C_0\ \text{on }K_\lambda,\qquad
 R_{G_\lambda}\geq c_0\ \text{on }X_\lambda\setminus K_\lambda
\]
for every $\lambda$. Put $p=2n/(n-2)$ and
$a_n=4(n-1)/(n-2)$. For each fixed $A\in\R$, there is
$C_A=C_A(n,V_0,c_0,C_0,A)$ such that, for every $\lambda$ and
$u\in W^{1,2}(X_\lambda)$, with $G=G_\lambda$,
\begin{equation}\label{eq:uniform-energy}
 \int_{X_\lambda}\abs u^p\dV_G=1,\quad E_G(u)\leq A
 \quad\Longrightarrow\quad
 \int_{X_\lambda}\bigl(\abs{du}_G^2+u^2\bigr)\dV_G\leq C_A.
\end{equation}
If, in addition, there are functions
$\phi_\lambda\in C_c^\infty(\operatorname{int}K_\lambda)$ and a
fixed $A_0\in\R$ such that
$\norm{\phi_\lambda}_{L^p(G_\lambda)}=1$ and
$E_{G_\lambda}(\phi_\lambda)\leq A_0$, then every normalized
$u$ satisfying
\[
 E_{G_\lambda}(u)\leq Y(X_\lambda,[G_\lambda])+\tau,
 \qquad 0<\tau<1,
\]
obeys the displayed estimate with $A=A_0+1$, uniformly in $\lambda$.
\end{lemma}

\begin{proof}
Write $X=X_\lambda$, $G=G_\lambda$, $K=K_\lambda$, and
$q=(n-2)/n$.
H\"older's inequality on the compact domain $K$ gives
\begin{equation}\label{eq:core-mass}
 \int_Ku^2\dV_G\leq
 \Vol_G(K)^{2/n}\left(\int_K\abs u^p\dV_G\right)^q\leq C_K.
\end{equation}
Combining this with the assumed scalar-curvature bounds yields
\begin{equation}\label{eq:uniform-coercivity}
 E_G(u)\geq
 a_n\int_X\abs{du}_G^2\dV_G
       +c_0\int_{X\setminus K}u^2\dV_G-C.
\end{equation}
This proves \eqref{eq:uniform-energy}. The assumed test functions give
$Y(X_\lambda,[G_\lambda])\leq A_0$, while
\eqref{eq:uniform-coercivity} gives a uniform lower bound. Hence the
specified near minimizers have energy at most $A_0+1$.
\end{proof}

For the family $G_{\eps,\delta}$, take
$K_\lambda=K_1\sqcup K_2$, with the fixed cores and curvature bounds
in Section~\ref{sec:comparison}. A fixed smooth function supported
in the interior of one core, normalized in $L^p$, supplies
$\phi_\lambda$ and $A_0$. Thus every hypothesis of
Lemma~\ref{lem:uniform} is uniform in $\eps$ and $\delta$.

The same proof applies to small relative $C^2$ perturbations of $G$:
the core volume and curvature remain controlled, and the scalar
curvature outside $K$ remains uniformly positive. This observation
gives a useful quantitative stability statement.

\begin{lemma}[Uniform stability]\label{lem:stability}
Let $n\geq3$ and let $(X_\lambda^n,G_\lambda)$ be a family of smooth
closed Riemannian manifolds with compact domains $K_\lambda$ having
nonempty interior. Assume there are constants $V_0,c_0>0$,
$C_0,B\geq0$, and $A_0\in\R$, independent of $\lambda$, such that
\[
 \begin{gathered}
 \Vol_{G_\lambda}(K_\lambda)\leq V_0,\qquad
 R_{G_\lambda}\geq-C_0\ \text{on }K_\lambda,\qquad
 R_{G_\lambda}\geq c_0\ \text{on }X_\lambda\setminus K_\lambda,\\
 \abs{\operatorname{Rm}(G_\lambda)}_{G_\lambda}\leq B
       \quad\text{on }X_\lambda.
 \end{gathered}
\]
Assume also that there are
$\phi_\lambda\in C_c^\infty(\operatorname{int}K_\lambda)$ with
$\norm{\phi_\lambda}_{L^p(G_\lambda)}=1$ and
$E_{G_\lambda}(\phi_\lambda)\leq A_0$, where
$p=2n/(n-2)$ and the energy uses $a_n=4(n-1)/(n-2)$.
There exist $C>0$ and $\sigma_0>0$, depending only on
$n,V_0,c_0,C_0,B,A_0$, with the following properties.
For every $\lambda$, every smooth Riemannian metric $H$ on
$X_\lambda$, and every $0\leq\sigma\leq\sigma_0$, if
\begin{equation}\label{eq:relative-C2}
 \sum_{\ell=0}^2\sup_{X_\lambda}
       \abs{\nabla_{G_\lambda}^{\ell}(H-G_\lambda)}_{G_\lambda}
       \leq\sigma,
\end{equation}
then, writing $G=G_\lambda$,
\begin{equation}\label{eq:uniform-stability}
 \abs{Y(X_\lambda,[H])-Y(X_\lambda,[G])}\leq C\sigma.
\end{equation}
In addition, if $H_0,H_1$ are smooth Riemannian metrics on
$X_\lambda$ satisfying
\begin{gather*}
 \sum_{\ell=0}^2\sup_{X_\lambda}
    \abs{\nabla_G^\ell(H_i-G)}_G\leq\sigma_0\quad(i=0,1),\\
 \sum_{\ell=0}^2\sup_{X_\lambda}
    \abs{\nabla_G^\ell(H_1-H_0)}_G\leq\sigma\leq\sigma_0,
\end{gather*}
then
$\abs{Y(X_\lambda,[H_1])-Y(X_\lambda,[H_0])}\leq C\sigma$.
All constants are independent of $\lambda$; for a family with a
growing neck they are therefore independent of its length.
\end{lemma}

\begin{proof}
Write $b=H-G$. The connection difference has components
\[
 A^k{}_{ij}=\tfrac12H^{k\ell}
  \bigl(\nabla_i b_{j\ell}+\nabla_j b_{i\ell}-\nabla_\ell b_{ij}\bigr),
\]
where $\nabla=\nabla_G$. The curvature difference with one index
raised is a sum of terms of the form $\nabla A$ and $A*A$.
Uniform curvature bounds for $G$ and \eqref{eq:relative-C2} imply
\begin{equation}\label{eq:metric-comparison}
 H^{-1}=G^{-1}+O_G(\sigma),\qquad
 dV_H=(1+O(\sigma))dV_G,\qquad
 \abs{R_H-R_G}\leq C\sigma.
\end{equation}
It follows that
\begin{align}
 \abs{E_H(u)-E_G(u)}
 &\leq C\sigma\int_{X_\lambda}
             \bigl(\abs{du}_G^2+u^2\bigr)\dV_G,
             \label{eq:stability-energy}\\
 \norm{u}_{L^p(H)}^2
 &=\bigl(1+O(\sigma)\bigr)\norm{u}_{L^p(G)}^2.
             \label{eq:stability-mass}
\end{align}
Both metrics satisfy the bounds used in Lemma~\ref{lem:uniform},
with common constants, for sufficiently small $\sigma$. Apply
\eqref{eq:stability-energy}--\eqref{eq:stability-mass} to normalized
near minimizers for $G$, and then to those for $H$. Their energies,
Dirichlet integrals, and $L^2$ integrals are uniformly bounded; taking
the near-minimizing errors to zero proves
\eqref{eq:uniform-stability}. For $H_0,H_1$, the bounds relative to
$G$ imply uniform curvature, volume, scalar-curvature, and test-function
bounds for $H_0$. The $G$-relative $C^2$ bound on $H_1-H_0$ gives
the corresponding $H_0$-relative bound with a uniform multiplicative
constant. Applying the energy and mass comparison directly to this
pair proves the last assertion, after decreasing $\sigma_0$ if needed.
\end{proof}

The uniform $L^2$ bound is essential here. A bound obtained from the
total volume by H\"older's inequality would grow with $L$ and would
not yield \eqref{eq:uniform-stability}.

\subsection{The lower bound on the exact cylindrical neck}\label{sec:lower}

We first prove the lower estimate for $G=G_{\eps,\delta}$.
Choose a smooth nonnegative function $u$ with
\begin{equation}\label{eq:near-minimizer}
 \int_{X_\eps}u^p\dV_G=1,\qquad
 E_G(u)\leq Y(X_\eps,[G])+\tau,\qquad 0<\tau<1.
\end{equation}
Lemma~\ref{lem:uniform} gives
\begin{equation}\label{eq:neck-integral}
 \int_{\mathcal C_L}\bigl(\abs{du}^2+u^2+u^p\bigr)\dV_G\leq C.
\end{equation}
For $L\geq8$, the cylinder contains at least $L/4$ disjoint slabs
of length two. At least one of them, say
$S=\Sph^{n-1}\times[s,s+2]$, satisfies
\begin{equation}\label{eq:small-slab}
 \int_S\bigl(\abs{du}^2+u^2+u^p\bigr)\dV_G\leq C/L.
\end{equation}

Choose a smooth function $\psi:\R\to[0,1]$ which equals one on
$(-\infty,0]$ and zero on $[1,\infty)$, with
$\abs{\psi'}\leq B$. On the neck put
\begin{equation}\label{eq:neck-cutoffs}
 \chi_1(t)=\psi(t-s),\qquad
 \chi_2(t)=\psi(s+2-t),
\end{equation}
and extend $\chi_1$ as one on the first core and zero on the second,
with the opposite extension for $\chi_2$. These functions satisfy
\begin{equation}\label{eq:cutoff-properties}
 \chi_1\chi_2=0,\qquad
 0\leq\chi_1^2+\chi_2^2\leq1,\qquad
 \abs{d\chi_j}\leq B.
\end{equation}
Outside $S$, exactly one cutoff equals one.

The localized functions $v_j=\chi_ju$ transfer isometrically to
compactly supported functions on
$(X_j\setminus\{p_j\},\gamma_{j,\delta})$. To see this even when
$S$ lies far from the midpoint, continue the product segment from
the $j$th core along its infinite exact cylindrical end; the cutoff
vanishes before that continuation ends. Extension by zero is smooth
because the cutoff is smooth and constant at its endpoints. Define
\begin{equation}\label{eq:localized-masses}
 m_j=\int\abs{v_j}^p\dV_{\gamma_{j,\delta}},\qquad M=m_1+m_2.
\end{equation}
The supports are disjoint, so \eqref{eq:small-slab} gives
\begin{equation}\label{eq:mass-loss}
 0\leq1-M
   =\int_S(1-\chi_1^p-\chi_2^p)u^p\dV_G\leq C/L.
\end{equation}

\subsubsection{Localization of the energy}

On $S$, the complete gradient expansion is
\begin{align}
 \sum_{j=1}^2\abs{d(\chi_ju)}^2-\abs{du}^2
 ={}&(\chi_1^2+\chi_2^2-1)\abs{du}^2\nonumber\\
 &+2u\langle\chi_1d\chi_1+\chi_2d\chi_2,du\rangle
       +u^2\bigl(\abs{d\chi_1}^2+\abs{d\chi_2}^2\bigr).
       \label{eq:gradient-expansion}
\end{align}
The first term is nonpositive, while the remaining terms are bounded
above by $C_B(\abs{du}^2+u^2)$. The potential contribution is also
nonpositive:
\[
 R_G(\chi_1^2+\chi_2^2-1)u^2\leq0,
 \qquad R_G=(n-1)(n-2)\quad\text{on }S.
\]
Outside $S$, the sum of the localized energy densities equals the
original density. Integration, \eqref{eq:small-slab}, and
Lemma~\ref{lem:puncture} therefore give
\begin{equation}\label{eq:fundamental-lower}
 E_G(u)\geq\sum_{j=1}^2E_{\gamma_{j,\delta}}(v_j)-C/L
       \geq Y_{1,\delta}m_1^q+Y_{2,\delta}m_2^q-C/L.
\end{equation}
This estimate allows arbitrary concentration in the neck; no
convergence or localization of Yamabe minimizers has been assumed.

\subsubsection{The nonnegative Yamabe bound}

Assume $Y_1,Y_2\geq0$ and put $A_0=\min\{Y_1,Y_2\}$.
For large $L$, the mass-loss estimate gives $M\in[1/2,1]$.
Since $0<q<1$,
\begin{equation}\label{eq:mass-powers}
 M^q\leq m_1^q+m_2^q\leq2^{1-q}M^q\leq2^{1-q}.
\end{equation}
Lemma~\ref{lem:flatten} and \eqref{eq:fundamental-lower} imply
\begin{align*}
 E_G(u)
 &\geq Y_1m_1^q+Y_2m_2^q-C\delta^2-C/L\\
 &\geq A_0(m_1^q+m_2^q)-C\delta^2-C/L\\
 &\geq A_0M^q-C\delta^2-C/L.
\end{align*}
The derivative of $s\mapsto s^q$ is bounded on $[1/2,1]$, so
\eqref{eq:mass-loss} gives $M^q\geq1-C/L$. Hence
\[
 E_G(u)\geq\min\{Y_1,Y_2\}-C(\delta^2+L^{-1}).
\]
Letting $\tau\to0$ in \eqref{eq:near-minimizer} proves the following
estimate. The argument uses only nonnegativity of $Y_j$; no sign
constraint on the auxiliary constants $Y_{j,\delta}$ is imposed.

\begin{proposition}\label{prop:comparison-lower}
Let $(X_j^n,h_j)$, $j=1,2$, be fixed smooth closed Riemannian
manifolds, with a common integer dimension $n\geq3$, nonnegative
Yamabe constants $Y_j=Y(X_j,[h_j])\geq0$, and fixed points
$p_j\in X_j$. Fix normal coordinate balls $B_{2r_*}(p_j)$ and a
smooth cutoff $\zeta:[0,\infty)\to[0,1]$ which is zero on
$[0,1]$ and one on $[2,\infty)$. For $0<\delta<r_*/4$, define
$h_{j,\delta}=e+\zeta(r/\delta)(h_j-e)$ in these charts, with
$e=\sum_i dy_i^2$, $r=\abs y$, and $h_{j,\delta}=h_j$ elsewhere.
Fix positive smooth $f_j$ on $X_j\setminus\{p_j\}$ equal to
$r^{-1}$ for $r\leq r_*$ and to one outside $B_{2r_*}(p_j)$,
and put $\gamma_{j,\delta}=f_j^2h_{j,\delta}$.
Assume $r_*$ is small enough that
\[
 R_{\gamma_{j,\delta}}\geq\tfrac12(n-1)(n-2)
 \quad\text{on }\{0<r\leq r_*\},\qquad
 j=1,2,\quad 0<\delta<r_*/4.
\]
For $0<4\eps<\delta$, let $G_{\eps,\delta}$ be the smooth metric
on $X_\eps=X_1\#X_2$ obtained by removing $\{r<\eps\}$ from
the two metrics $\gamma_{j,\delta}$ and identifying their boundary
spheres by $I_\eps(y)=\eps^2y/\abs y^2$. Its exact product neck
has length $L=2\log(\delta/\eps)$.
There exist $C>0$, $0<\delta_0<r_*/4$, and $L_0\geq8$,
depending only on the fixed metrics, points, charts, $f_j$, and
$\zeta$, such that for every pair $(\eps,\delta)$ with
$0<4\eps<\delta<\delta_0$ and $L\geq L_0$,
\begin{equation}\label{eq:comparison-lower}
 Y(X_\eps,[G_{\eps,\delta}])
       \geq\min\{Y_1,Y_2\}-C(\delta^2+L^{-1}).
\end{equation}
\end{proposition}

The proof includes $Y_j=0$: it does not require flattening to preserve
nonnegativity of $Y_{j,\delta}$.

\subsection{Passage to the conformal infinity}\label{sec:passage}

\subsubsection{The approximate boundary class}

Extend \eqref{eq:Gamma-overlap} over the two sides by the metrics
$f_j^2h_j$. This defines a global cylindrical representative
$\Gamma_\eps$ of $[\widetilde h_\eps]$. Use the original coordinates
on the cores and the common product coordinates in the neck to
compare it with $G=G_{\eps,\delta}$.

The two metrics agree outside the coordinate balls of radius
$2\delta$. On the remaining portions of either side,
\eqref{eq:cylindrical-normal} and the derivative bounds for the
flattening cutoff give a relative $C^2$ error of order $\delta^2$.
On the overlap the stronger bound \eqref{eq:seam-error} applies.
Thus
\begin{equation}\label{eq:Gamma-G}
 \sum_{\ell=0}^2
       \abs{\nabla_G^\ell(\Gamma_\eps-G)}_G\leq C\delta^2.
\end{equation}
Lemma~\ref{lem:stability} yields
\begin{equation}\label{eq:approx-comparison}
 \abs{Y(X_\eps,[\widetilde h_\eps])
               -Y(X_\eps,[G_{\eps,\delta}])}\leq C\delta^2.
\end{equation}
Combining this with Proposition~\ref{prop:comparison-lower} gives
\begin{equation}\label{eq:two-scale-bound}
 Y(X_\eps,[\widetilde h_\eps])\geq\min\{Y_1,Y_2\}
       -C\left(\delta^2+\frac{1}{2\log(\delta/\eps)}\right).
\end{equation}
Choose $\delta=\eps^{1/2}$. For small $\eps$, the scale conditions
hold and $L=\abs{\log\eps}$. Therefore
\begin{equation}\label{eq:approx-lower}
 Y(X_\eps,[\widetilde h_\eps])\geq\min\{Y_1,Y_2\}
       -C\bigl(\eps+\abs{\log\eps}^{-1}\bigr).
\end{equation}
More generally, $\delta=\eps^\alpha$ for any fixed $0<\alpha<1$
gives an error of order
$\eps^{2\alpha}+((1-\alpha)\abs{\log\eps})^{-1}$.
These choices provide convenient estimates rather than an optimal rate.

\subsubsection{The exact boundary class and weak nondegeneracy}

In the nondegenerate case the interior Einstein correction leaves the
approximate conformal infinity unchanged, so
$[h_\eps]=[\widetilde h_\eps]$. In the weakly nondegenerate case, choose the finite-dimensional boundary deformation spaces with support
in fixed cores $K_j=X_j\setminus B_{r_*}(p_j)$, where $r_*>0$ is
fixed. If $q_{j,\eps}$ are the resulting boundary corrections, set
\begin{equation}\label{eq:eta}
 \eta_\eps=\sum_{j=1}^2
       \norm{q_{j,\eps}}_{C^2(K_j,h_j)}.
\end{equation}
 We have the boundary representatives
\begin{equation}\label{eq:exact-correction}
 h_\eps=\widetilde h_\eps+q_\eps,
 \qquad q_\eps=q_{1,\eps}+q_{2,\eps}.
\end{equation}
Here $q_{j,\eps}$ is supported in $K_j$ and vanishes near the neck.
 These are precisely the boundary deformation
properties used from \cite[Sections~2.2, 5, and~6]{MP}.

In cylindrical representatives the perturbation is $f_j^2q_{j,\eps}$
on $K_j$ and zero near the neck. Since $f_j$ is fixed on its support,
its relative $C^2$ norm is at most $C\eta_\eps$. The core--collar
geometry is unchanged up to a uniformly small perturbation.
Lemma~\ref{lem:stability} consequently gives
\begin{equation}\label{eq:exact-comparison}
 \abs{Y(X_\eps,[h_\eps])-Y(X_\eps,[\widetilde h_\eps])}
       \leq C\eta_\eps.
\end{equation}
Since $\eta_\eps\to0$, equations~\eqref{eq:approx-lower} and \eqref{eq:exact-comparison}
prove \eqref{eq:main-lower}. If $Y_1,Y_2>0$, the lower estimate is
strictly positive for small $\eps$. This completes the proof of
Theorem~\ref{thm:main2}.


\section{On the nondegeneracy of AdS--Taub--Bolt metrics}
\label{sec:atb-nondegeneracy}

Let \(\overline M\) be the disk bundle of absolute Euler number one
over \(S^2\), and let \(M\) be its interior, including its zero
section. We write \(\partial M=\partial\overline M\).
We consider the degree-one
AdS--Taub--Bolt metrics \(g_s\), \(2<s<\infty\), and set \(s_*=2+\sqrt3\).
The fold at \(s_*\) refers to the turning point of the conformal-boundary
map along the family \(s\mapsto g_s\), with \(4n_s\) from
\eqref{atb:parameters} as the Berger parameter.
Section~\ref{atb:fold} verifies that the critical point of this scalar
map is nondegenerate.
For a four-dimensional Einstein metric with \(\Ric(g)=-3g\), write
\[
 L_g=\nabla^*\nabla-2\Rm,\qquad
 (\Rm h)_{ab}=R_{acbd}h_{cd}.
\]
Here \(\nabla^*\nabla\) is nonnegative,
\(R(X,Y)Z=[\nabla_X,\nabla_Y]Z-\nabla_{[X,Y]}Z\), and
\(R_{abij}=\langle R(e_i,e_j)e_b,e_a\rangle\) in an orthonormal frame.
Thus \(\Rm g=\Ric\). Repeated indices are summed. We use the divergence
\((\delta h)_j=-\nabla^ih_{ij}\) and \(\Delta=-\operatorname{div}\nabla\).
We say that \(g\) is \emph{strictly nondegenerate} if every symmetric
covariant two-tensor \(h\) with \(\int_M|h|_g^2\,dV_g<\infty\) and
\(L_gh=0\) in distributions is zero. The operator acts on the full
symmetric tensor bundle. In the notation of \cite[Eq.~(7) and
Def.~3]{MP}, \(S^2_0\) denotes the symmetric square of the rescaled
cotangent bundle, which agrees with the ordinary bundle in the interior.
Write \(L_s=L_{g_s}\).

The proof of Theorem \ref{localtheorem} uses a direct coercivity estimate at \(s=20\) and a real
analytic Fredholm argument on the full parameter interval. At \(s_*\),
the boundary metric is stationary along the family. A suitably
parametrized derivative of the Einstein metrics then gives an \(L^2\)
infinitesimal deformation, whose nontriviality is detected by the
variation of the bolt area.

\subsection{The AdS-Taub-Bolt family}

Theorem \ref{atb:regularity} is the four-dimensional case of \cite[Theorem~A]{CDLS}. In these
coordinates let \(\bar g=t^2\Phi^*g\). The conformal change formula for
Ricci curvature, using \(|dt|_{\bar g}=1\), gives
\[
 t\,\Ric(\bar g)+2\operatorname{Hess}_{\bar g}t
       +(\operatorname{div}_{\bar g}\nabla^{\bar g}t)\bar g=0.
\]
At \(t=0\), the normal component yields
\(\operatorname{div}_{\bar g}\nabla^{\bar g}t=0\), since
\(\operatorname{Hess}_{\bar g}t(\partial_t,\partial_t)=0\).
The tangential Hessian is \(\tfrac12\partial_t g_t\), hence
\(\partial_t g_t|_{t=0}=0\). Taylor's theorem now gives, for every \(k\ge2\),
\[
 g_t=\hat g+\sum_{j=2}^k t^j g^{(j)}+O(t^{k+1}),
\]
with smooth boundary tensors \(g^{(j)}\). For the family below we use a
common smooth compactification given explicitly by \eqref{atb:compact}.

\smallskip
Let \(d\Omega^2\) be the unit round metric on \(S^2\). For \(s>2\), set
\begin{equation}\label{atb:parameters}
 n_s=N_s^2=\frac{s-2}{6(s^2-1)},\quad N_s>0,\qquad
 r_b=sN_s,\qquad
 M_s=\frac{m_s}{N_s}=\frac{s^4+4s^3-6s^2+12s-3}{12(s^2-1)} .
\end{equation}
With \(B=r^2-N_s^2\) and \(\sigma_3=d\psi+\cos\theta\,d\phi\), the
metric for \(r>r_b\) is
\begin{equation}\label{atb:metric}
 \begin{aligned}
 g_s&=A_s^{-1}dr^2+B\,d\Omega^2+4N_s^2 A_s\sigma_3^2,\\
 A_s(r)&=\frac{r^4+(1-6N_s^2)r^2-2m_s r+N_s^2-3N_s^4}{B}.
 \end{aligned}
\end{equation}
On the complement of the poles the fiber variable \(\psi\) has period
\(4\pi\). In this local expression let \(\tau=\psi/2\), so
\(\eta=\sigma_3/2=d\tau+\tfrac12\cos\theta\,d\phi\).
Locally setting \(\tau_{\mathrm N}=\tau+\phi/2\) and
\(\tau_{\mathrm S}=\tau-\phi/2\) gives the connection forms
\begin{equation}\label{atb:connection}
 \begin{aligned}
 \eta_{\mathrm N}&=d\tau_{\mathrm N}
                   +\tfrac12(\cos\theta-1)d\phi,\\
 \eta_{\mathrm S}&=d\tau_{\mathrm S}
                   +\tfrac12(\cos\theta+1)d\phi,
 \qquad \tau_{\mathrm N}=\tau_{\mathrm S}+\phi\pmod{2\pi}.
 \end{aligned}
\end{equation}
Both fiber angles have period \(2\pi\). In local base coordinates
\(p=\sin\theta\cos\phi,\ q=\sin\theta\sin\phi\), the two base terms
are \(-(p\,dq-q\,dp)/(2(1+\cos\theta))\) near the north pole and
\((p\,dq-q\,dp)/(2(1-\cos\theta))\) near the south pole. They are
therefore smooth at the respective poles. The transition in
\eqref{atb:connection}
glues the two forms to a smooth connection on the circle bundle
of absolute degree one. Its curvature has
\(\int_{S^2}d\eta/(2\pi)=-1\) in the standard spherical orientation.
The radial parameters in \cite[Example~7.5]{Anderson} are \(E_s=4n_s\)
and \(F_s=4Z_s\), with \(Z_s\) as below. Indeed, the angular expression \(d\tau+\cos\theta\,d\phi\) in
(7.13) in \cite[Example~7.5]{Anderson} gives normalized curvature integral \(-2\) at the \(2\pi\) period
specified in (7.16), in the same orientation. Equation~\eqref{atb:connection}
gives the degree-one normalization at that period.

Put \(x=r/N_s\), \(D=x^2-1\), and write \(n=n_s\) in formulas
involving one metric. Then \(A_s(N_s x)=a_s(x)=Z_s(x)/D\),
where
\begin{equation}\label{atb:Z}
 \begin{aligned}
 Z_s(x)&=nx^4+(1-6n)x^2-2M_sx+1-3n=(x-s)Q_s(x),\\
 Q_s(x)&=nx^3+nsx^2+(1-6n+ns^2)x-(1-3n)/s .
 \end{aligned}
\end{equation}
The parameters can be obtained by imposing \(Z_s(s)=0\) and
\(Z_s'(s)=(s^2-1)/2\). Indeed, if \(a_s(s)=0\) and
\(a_s'(s)=c>0\), the leading coefficients of \(d\rho^2\) and
\(\rho^2\eta^2\) in the metric at \(x=s+\rho^2\) are \(4n/c\) and
\(16nc\), respectively. At the \(2\pi\) fiber period in
\eqref{atb:connection}, regularity requires \(c=1/2\).
Solving the two linear conditions on \(Z_s\)
for \(n,M_s\) gives the parameters above. For these values,
\[
 Q_s(s)=\frac{s^2-1}{2},\qquad
 Q_s'(x)=3nx^2+2nsx+1-6n+ns^2>0\quad(x\ge s),
\]
where \(0<n<1/6\). This proves \(a_s>0\) for \(x>s\).
Use \(x=s+\rho^2\) on the fixed disk bundle and put
\(b_s(u)=Q_s(s+u)/((s+u)^2-1)\). Then
\begin{equation}\label{atb:boltmetric}
 g_s=\frac{4n_s}{b_s(\rho^2)}d\rho^2+
       16n_s\rho^2 b_s(\rho^2)\eta^2+
       n_s\bigl((s+\rho^2)^2-1\bigr)d\Omega^2.
\end{equation}
At \(\rho=0\), both coefficients of \(d\rho^2\) and \(\rho^2\eta^2\)
are \(8n_s\), since \(b_s(0)=1/2\). Their differences from \(8n_s\)
are smooth multiples of \(\rho^2\). In either bundle trivialization
write \(\eta=d\tau_{\mathrm{loc}}+\mathfrak a\) with \(\mathfrak a\)
smooth on the base. In the fiber coordinates
\(X=\rho\cos\tau_{\mathrm{loc}},\ Y=\rho\sin\tau_{\mathrm{loc}}\),
the forms \(\rho\,d\rho=X\,dX+Y\,dY\) and
\(\rho^2d\tau_{\mathrm{loc}}=X\,dY-Y\,dX\) are smooth, and
\(d\rho^2+\rho^2d\tau_{\mathrm{loc}}^2=dX^2+dY^2\).
The corrections to the flat fiber metric are smooth multiples of
\((\rho\,d\rho)^2\) and \((\rho^2d\tau_{\mathrm{loc}})^2\).
The cross term with the connection is a smooth multiple of
\(\rho^2d\tau_{\mathrm{loc}}\,\mathfrak a\).
These identities give a smooth positive metric across the zero section
\(B_0\), with coefficients real analytic in \(s\). The induced metric
and area of the bolt are
\begin{equation}\label{atb:area}
 g_s|_{TB_0}=\frac{s-2}{6}\,d\Omega^2,\qquad
 \operatorname{Area}_{g_s}(B_0)=\frac{2\pi}{3}(s-2).
\end{equation}

Near infinity take \(z=(1+\rho^2)^{-1}\), so
\(c_s=zx=1+(s-1)z\). Set \(q_s(z)=z^2a_s(z^{-1}+s-1)\). Then
\begin{equation}\label{atb:compact}
 \begin{aligned}
 q_s(z)&=
 \frac{n_sc_s^4+(1-6n_s)c_s^2z^2-2M_sc_sz^3+(1-3n_s)z^4}{c_s^2-z^2},\\
 z^2g_s&=\frac{n_s}{q_s(z)}dz^2+16n_sq_s(z)\eta^2+
            n_s(c_s^2-z^2)d\Omega^2.
 \end{aligned}
\end{equation}
As \(q_s(0)=n_s\), the compactification is smooth and positive, and
\(|dz|_{z^2g_s}=1\) at \(z=0\). Its boundary metric is
\(\gamma_s=n_s d\Omega^2+16n_s^2\eta^2\), with Berger representative
\(n_s^{-1}\gamma_s=d\Omega^2+16n_s\eta^2\).
The compactified coefficients and their derivatives are uniformly
bounded, and the metrics uniformly positive, on compact parameter
intervals. On each such interval this follows from the explicit
denominators in \eqref{atb:compact} and from \(n_s>0\).
The bolt is smooth, and a curve escaping to infinity has length
bounded below by the radial length \(\int^r A_s(u)^{-1/2}\,du\).
The asymptotic \(A_s(r)=r^2+O(1)\) therefore gives completeness.

\subsection{Curvature on symmetric two-tensors}

Fix \(s\) and write \(N=N_s\) and \(A=A_s\). Choose orbit forms
\(\sigma_1,\sigma_2,\sigma_3\) with
\(\sigma_1^2+\sigma_2^2=d\Omega^2\) and
\(d\sigma_i=\sigma_j\wedge\sigma_k\) for cyclic permutations of
\((1,2,3)\). For example, one can take
\(\sigma_1=-\sin\psi\,d\theta+\cos\psi\sin\theta\,d\phi\) and
\(\sigma_2=\cos\psi\,d\theta+\sin\psi\sin\theta\,d\phi\).
In the orthonormal coframe
\[
 e^0=A^{-1/2}dr,\quad e^1=\sqrt B\,\sigma_1,\quad e^2=\sqrt B\,\sigma_2,
 \quad e^3=2N\sqrt A\,\sigma_3,
\]
set \(\alpha=r\sqrt A/B\), \(\gamma=A'/(2\sqrt A)\),
\(\mu=1/(2N\sqrt A)\), and \(\nu=2N\sqrt A/B\), with primes here
denoting \(r\)-derivatives. With \(e^{ij}=e^i\wedge e^j\), exterior
differentiation gives
\[
 de^0=0,\quad de^1=\alpha e^{01}+\mu e^{23},\quad
 de^2=\alpha e^{02}-\mu e^{13},\quad
 de^3=\gamma e^{03}+\nu e^{12}.
\]
The skew connection forms determined by
\(de^a=-\omega_{ab}\wedge e^b\) have independent entries
\[
 \omega_{10}=\alpha e^1,\quad \omega_{20}=\alpha e^2,\quad
 \omega_{30}=\gamma e^3,\quad
 \omega_{12}=(\mu-\nu/2)e^3,\quad
 \omega_{23}=(\nu/2)e^1,\quad \omega_{31}=(\nu/2)e^2 .
\]
Put
\[
 \begin{aligned}
 T&=\alpha^2-\mu\nu+3\nu^2/4
   =\frac{A(r^2+3N^2)}{B^2}-\frac1B,\\
 U&=\nu(\gamma-\alpha)=\frac{NA'}{B}-\frac{2Nr A}{B^2},\\
 H&=\sqrt A\,\alpha'+\alpha^2=\alpha\gamma-\nu^2/4,\qquad
 J=\sqrt A\,\gamma'+\gamma^2=A''/2.
 \end{aligned}
\]
Using \(\sqrt A\,\mu'=-\gamma\mu\) and
\(\sqrt A\,\nu'=(\gamma-2\alpha)\nu\) in
\(\Omega_{ab}=d\omega_{ab}+\omega_{ac}\wedge\omega_{cb}\) gives
\begin{equation}\label{atb:curvature}
 \begin{aligned}
 \Omega_{01}&=-He^{01}+\tfrac12 Ue^{23},&
 \Omega_{02}&=-He^{02}-\tfrac12 Ue^{13},\\
 \Omega_{03}&=-Je^{03}-Ue^{12},&
 \Omega_{12}&=-Te^{12}-Ue^{03},\\
 \Omega_{13}&=-He^{13}-\tfrac12 Ue^{02},&
 \Omega_{23}&=-He^{23}+\tfrac12 Ue^{01}.
 \end{aligned}
\end{equation}
For example, the \(e^{23}\) coefficient of \(\Omega_{01}\) is
\(-\alpha\mu+\alpha(\mu-\nu/2)+\gamma\nu/2=U/2\).
The \(e^{03}\) coefficient of \(\Omega_{12}\) is
\(\sqrt A\,(\mu-\nu/2)'+\gamma(\mu-\nu/2)=-U\), and its
\(e^{12}\) coefficient is
\((\mu-\nu/2)\nu-\nu^2/4-\alpha^2=-T\).
The curvature components are read from
\(\Omega_{ab}=\sum_{i<j}R_{abij}e^{ij}\).

In the \(x\) variable,
\begin{equation}\label{atb:TU}
 T=\frac{a_s(x)(x^2+3)}{nD^2}-\frac1{nD},\qquad
 U=\frac{a_s'(x)}{nD}-\frac{2xa_s(x)}{nD^2}.
\end{equation}
With primes now denoting \(x\)-derivatives, the polynomial \(Z=Z_s\)
satisfies
\[
 (Z''+2)D-4xZ'+4Z=0,\qquad Z-xZ'+D+3nD^2=0 .
\]
Differentiating \(a_s=Z/D\) gives
\[
 \begin{aligned}
 2n(J-T)&=\frac{(Z''+2)D-4xZ'+4Z}{D^2},\\
 2n\left(-H-\frac{T-3}{2}\right)&=\frac{Z-xZ'+D+3nD^2}{D^2}.
 \end{aligned}
\]
Thus \(J=T\) and \(-H=(T-3)/2\).
Write \(k=(T-3)/2\). In \eqref{atb:curvature}, all diagonal Ricci
entries are \(2k-T=-3\), and components with exactly three distinct
indices vanish. Thus \(\Ric(g_s)=-3g_s\), including at the bolt by
smoothness.

To compute the curvature action, let \(E_{aa}=e^a\otimes e^a\) and
\(H_{ab}=(e^a\otimes e^b+e^b\otimes e^a)/\sqrt2\) for \(a<b\).
The diagonal subspace has matrix
\[
 \begin{pmatrix}
 0&k&k&-T\\ k&0&-T&k\\ k&-T&0&k\\ -T&k&k&0
 \end{pmatrix}.
\]
Its eigenvalues are \(-3,3-2T,T,T\), with respective directions
\(g\), \(E_{00}-E_{11}-E_{22}+E_{33}\), \(E_{00}-E_{33}\), and
\(E_{11}-E_{22}\). The directions \(H_{03},H_{12}\) each have eigenvalue
\(T\). Their mutual coupling is
\(R_{0132}+R_{0231}=-U/2+U/2=0\).
The pairs \((H_{01},H_{23})\) and \((H_{02},H_{13})\) give the
respective matrices
\[
 \begin{pmatrix}-k&-3U/2\\-3U/2&-k\end{pmatrix},
 \qquad
 \begin{pmatrix}-k&3U/2\\3U/2&-k\end{pmatrix}.
\]
For instance, the coupling in the first pair is
\(R_{0213}+R_{0312}=-3U/2\). The full eigenvalue list, with entries
counted according to these blocks, is
\[
 -3\ (1),\qquad 3-2T\ (1),\qquad T\ (4),\qquad
 \frac{3-T+3U}{2}\ (2),\qquad \frac{3-T-3U}{2}\ (2).
\]

For the curvature bound it is useful to combine \(T\) and \(U\).
Substitution of \(a_s=Z_s/D\) in \eqref{atb:TU} gives, with \(Z=Z_s\),
\[
 nD^3(1-T\pm U)
 =nD^3+D^2-(x^2+3\pm4x)Z\pm DZ'
 =2\bigl(M_s\mp(1-4n)\bigr)(x\pm1)^3.
\]
Substituting the parameters and canceling gives
\begin{equation}\label{atb:weyl}
 1-T+U=\frac{(s-1)^3(s+7)}{(s-2)(x-1)^3},\qquad
 1-T-U=\frac{(s+1)^4}{(s-2)(x+1)^3}.
\end{equation}
Both quantities in \eqref{atb:weyl} are positive. The differences
between \(3-2T\) and the eigenvalues \(T\) and \((3-T\pm3U)/2\)
are \(3(1-T)\) and \(3(1-T\mp U)/2\), respectively. Since \(T<1\),
\(3-2T\) also exceeds \(-3\). Hence the largest eigenvalue is
\begin{equation}\label{atb:kappa}
 \kappa_s=3-2T=1+O(x^{-3}).
\end{equation}
The estimate is uniform on compact \(s\)-intervals and extends over
the bolt by continuity.

\subsection{Coercivity and an invertible parameter}

For a real smooth compactly supported symmetric tensor \(h\), define
\((\mathcal Ch)_{ijk}=\nabla_i h_{jk}-\nabla_j h_{ik}\) and
write \(\Q_s[h]=(L_sh,h)_{L^2(g_s)}\). We omit the subscript \(s\)
from the norms when the metric is fixed. The integrated Codazzi identity
gives
\begin{equation}\label{atb:codazzi}
 \Q_s[h]=\tfrac12\|\mathcal Ch\|_2^2+\|\delta h\|_2^2
             +3\|h\|_2^2-(\Rm h,h)_{L^2}.
\end{equation}
Indeed, the commutator on the contracted indices is
\(
 \sum_i([\nabla_i,\nabla_j]h)_{ik}=\Ric_{jp}h_{pk}-(\Rm h)_{jk}.
\)
Here \([\nabla_i,\nabla_j]h_{ak}
=-R_{paij}h_{pk}-R_{pkij}h_{ap}\), so the two contracted terms
give the Ricci and curvature actions with the signs displayed.
Integrating first in \(i\), commuting derivatives, and integrating
the divergence term in \(j\) yields
\[
 \int_M (\nabla_i h_{jk})(\nabla_j h_{ik})\,dV_g
 =\|\delta h\|_2^2+3\|h\|_2^2+(\Rm h,h)_{L^2}.
\]
Expanding \(\|\mathcal Ch\|_2^2/2\) and using
\(\Q_s[h]=\|\nabla h\|_2^2-2(\Rm h,h)_{L^2}\) gives \eqref{atb:codazzi}.
For complex tensors the \(L^2\) product is Hermitian, linear in its
first argument. Since \(L_s\) has real coefficients and is formally
symmetric, \(\Q_s[h_1+ih_2]=\Q_s[h_1]+\Q_s[h_2]\) for real
\(h_1,h_2\). The cross integral in the integration by parts formula
then reads
\(
 \operatorname{Re}\int_M
   (\nabla_i h_{jk})\,\overline{\nabla_j h_{ik}}\,dV_g
\).
Summing the real identities gives \eqref{atb:codazzi} for complex
tensors as well.

With \(u=|h|\), one quarter of the defining expression for \(\Q_s\)
and three quarters of \eqref{atb:codazzi}, together with Kato's inequality,
give
\[
 \begin{aligned}
 \Q_s[h]&=\tfrac14\|\nabla h\|_2^2
   +\tfrac38\|\mathcal Ch\|_2^2+\tfrac34\|\delta h\|_2^2
   +\tfrac94\|h\|_2^2-\tfrac54(\Rm h,h)_{L^2}\\
 &\ge \tfrac14\int_M (|du|^2+(9-5\kappa_s)u^2)\,dV_g.
 \end{aligned}
\]
Here \(u\in H^1\), and \(|du|\le|\nabla h|\) follows by applying the
chain rule to \(\sqrt{|h|^2+\epsilon^2}-\epsilon\) and letting
\(\epsilon\downarrow0\).
For any smooth positive \(w\), write \(f=u/w\). The difference
\(|du|^2-w^2|df|^2\) equals \(\langle d(wf^2),dw\rangle\). Our sign
convention for \(\Delta\) therefore gives
\[
 \int_M |du|^2\,dV_g
 =\int_M w^2|d(u/w)|^2\,dV_g
    +\int_M\frac{\Delta w}{w}u^2\,dV_g.
\]
This identity holds for compactly supported \(H^1\) functions by
density. Thus
\begin{equation}\label{atb:weighted}
 \Q_s[h]\ge \int_M F\,|h|^2\,dV_g,\qquad
 F=\tfrac14\bigl(\Delta w/w+9-5\kappa_s\bigr).
\end{equation}

\begin{lemma}\label{atb:seed}
At \(s=20\), \(\Q_{20}[h]\ge\frac18\|h\|_2^2\) for every smooth
compactly supported symmetric two-tensor.
\end{lemma}

\begin{proof}
Here \(n=1/133\), \(M_{20}=21093/532\), and \(a_{20}=P/(266D)\), where
\(P=2x^4+254x^2-21093x+260\) and \(x\ge20\).
Take \(w=r^{-3}\), smooth and positive on the completed manifold.
The volume form is \(2NB\,dr\) times the fixed orbit volume form, and
\(g^{rr}=A\). Hence \(\Delta f=-B^{-1}(BAf')'\) for radial \(f\).
Using \(A(r)=P(x)/(266D)\) and \(r=Nx\), we obtain
\[
 \begin{aligned}
 \frac{\Delta w}{w}&=\frac{3\,\partial_r A}{r}+\frac{6A}{B}-\frac{12A}{r^2}\\
 &=\frac{3(P'D-2xP)}{2xD^2}+\frac{3P}{D^2}-\frac{6P}{x^2D}
   =\frac{-1524x^2+189837x-3120}{2x^2D},
 \end{aligned}
\]
where \(P'\) is the \(x\)-derivative.
Using \(\kappa_{20}=3-2T\) from \eqref{atb:kappa} with
\(T=(x^2+3)P/(2D^3)-133/D\), we obtain
\[
 F-\frac18=\frac{P_8(x)}{8x^2D^3},\qquad
 \begin{aligned}
 P_8(x)={}&7x^8-1545x^6-21093x^5+15429x^4\\
          &-1012464x^3+9869x^2+189837x-3120.
 \end{aligned}
\]
The binomial expansion at \(x=20+t\) is
\[
 \begin{aligned}
 P_8(20+t)={}&7t^8+1120t^7+76855t^6+2929507t^5+67036129t^4\\
 &+923049856t^3+7124851629t^2+24420955797t+7199069220.
 \end{aligned}
\]
Every coefficient is positive, so \(F>1/8\) for \(x\ge20\).
The estimate follows from \eqref{atb:weighted}.
\end{proof}

\subsection{\texorpdfstring{The \(L^2\) realization}{The L2 realization}}

For a tensor bundle with the metric and connection induced by \(g_s\),
write \(H^j(g_s)\) for the Sobolev space with norm
\(\|u\|_{H^j(g_s)}^2=\sum_{i=0}^j\|\nabla^i u\|_{L^2(g_s)}^2\),
where derivatives are taken weakly. We use complex coefficients when
discussing operator families.

\begin{lemma}\label{atb:fredholm}
For each \(s>2\) the maximal distributional \(L^2(g_s)\) domain of
\(L_s\) is \(H^2(g_s)\). On this domain \(L_s\) is self-adjoint, and
the bounded map \(L_s:H^2(g_s)\to L^2(g_s)\) is Fredholm of index zero.
In particular, \(L_{20}:H^2(g_{20})\to L^2(g_{20})\) is an
isomorphism.
\end{lemma}

\begin{proof}
Fix \(s\). By \eqref{atb:kappa}, \(\kappa_s\le2\) sufficiently
far out. For smooth tensors compactly supported in that end,
\eqref{atb:codazzi} gives \(\Q_s[h]\ge\|h\|_2^2\). Cauchy--Schwarz
then gives
\begin{equation}\label{atb:end}
 \|h\|_2\le \|L_s h\|_2.
\end{equation}

We record the global regularity argument. In boundary coordinates
\((z,y)\), center charts at \((z_j,y_j)\) with dyadic heights \(z_j\)
and with tangential centers on grids of mesh comparable to \(z_j\).
Use \(z=z_jt\), \(y=y_j+z_jv\) in each chart, on fixed nested boxes
with \(t\) bounded above and bounded away from zero. A finite boundary
atlas and these rescaled boxes give a cover by the smaller boxes with
bounded overlap of the larger ones. By \eqref{atb:compact}, the metric
in the rescaled coordinates is \(t^{-2}\) times a uniformly positive
matrix with uniformly bounded derivatives. The same holds for the
required coefficient bounds in the finite collection of charts
covering the compact region, including the bolt.

The principal symbol of \(L_s\) is \(|\xi|_{g_s}^2\operatorname{Id}\).
On a smaller box \(U_0\) with larger box \(U_1\), interior elliptic
regularity gives
\[
 \|h\|_{H^2(U_0)}
 \le C_s\bigl(\|L_s h\|_{L^2(U_1)}+\|h\|_{L^2(U_1)}\bigr)
\]
also for distributional \(h,L_sh\in L^2(U_1)\). On these boxes the
coordinate and metric Sobolev norms are uniformly equivalent.
Squaring and summing the local estimates over the cover gives
\begin{equation}\label{atb:regularity-estimate}
 \|h\|_{H^2(g_s)}
 \le C_s\bigl(\|L_sh\|_{L^2(g_s)}+\|h\|_{L^2(g_s)}\bigr).
\end{equation}
The coefficient bounds also make \(L_s:H^2\to L^2\) bounded.
Thus the distributional domain is \(H^2(g_s)\), as in
\cite[Lemma~4.8]{Lee}. The same bounds and argument apply to
\(\nabla^*\nabla+3\) on one-forms.

For density, take \(\chi_R=\zeta(\log(1+r)/R)\), where
\(\zeta\in C^\infty([0,\infty))\) equals one on \([0,1]\) and zero
on \([2,\infty)\). The first and second covariant derivatives of
\(\log(1+r)\) are bounded. On the end this follows from
\(\log(1+r)=-\log z+\log(z(1+r))\) in the rescaled charts, where
\(z(1+r)\) is smooth and positive up to \(z=0\). Near the bolt \(r\)
is smooth. Thus \(|d\chi_R|+|\nabla^2\chi_R|\le C_s/R\) for \(R\ge1\),
and the product rule and dominated convergence give
\(\chi_R h\to h\) in \(H^2\). Approximation in compact charts
then gives density of smooth compactly supported tensors. Using just
first derivatives gives the same density in \(H^1\).

Apply \eqref{atb:end} to \(\xi h\), where \(\xi\) vanishes off the end
and equals one sufficiently far out. The estimate extends to \(\xi h\)
by approximation with end-supported compactly supported tensors.
The commutator \([L_s,\xi]\) is first order with compact support.
It follows that \(\|h\|_2\le C(\|L_s h\|_2+\|h\|_{H^1(K_1)})\)
for some compact region \(K_1\). Take a smooth cutoff \(\vartheta=1\)
near \(K_1\) supported in a slightly larger compact region \(K\).
Integration by parts and the product rule yield
\[
 \|\nabla(\vartheta h)\|_2^2
 \le \|\nabla^*\nabla(\vartheta h)\|_2\,\|\vartheta h\|_2
 \le C_s\|h\|_{H^2}\,\|h\|_{L^2(K)}.
\]
Together with the \(L^2\) bound for \(\vartheta h\), Young's
inequality gives
\(\|h\|_{H^1(K_1)}\le\epsilon\|h\|_{H^2}
+C_{\epsilon,s}\|h\|_{L^2(K)}\).
Substituting into \eqref{atb:regularity-estimate} and taking
\(\epsilon\) small gives
\begin{equation}\label{atb:compact-estimate}
 \|h\|_{H^2(g_s)}
 \le C_s\bigl(\|L_sh\|_{L^2(g_s)}+\|h\|_{L^2(K,g_s)}\bigr)
\end{equation}
for some compact \(K\subset M\).
By Rellich compactness on a compact neighborhood of \(K\), any bounded
sequence in \(H^2\) has a subsequence converging in \(L^2(K)\).
Applied to the unit ball of the kernel, \eqref{atb:compact-estimate}
makes that subsequence Cauchy in \(H^2\). The kernel is thus
finite-dimensional. On its \(H^2\)-orthogonal complement the same
argument yields \(\|h\|_{H^2}\le C_s\|L_s h\|_2\). Otherwise there
would be unit vectors in that complement with \(L_s h\to0\), and
\eqref{atb:compact-estimate} would give a subsequential limit of norm one
in both the kernel and its orthogonal complement. The estimate implies
that the range is closed, by taking the preimages of a convergent
sequence in the range in this complement.

Formal self-adjointness and density give symmetry of \(L_s\) on
\(H^2\subset L^2\). If \(u\) belongs to the domain of the Hilbert
space adjoint, testing against smooth compactly supported tensors
gives \(L_su\in L^2\) in distributions. By
\eqref{atb:regularity-estimate}, \(u\in H^2\). Thus the adjoint domain
is \(H^2\) and the realization is self-adjoint. The orthogonal
complement of the range is the \(H^2\) kernel, so the bounded map
\(L_s:H^2\to L^2\) is Fredholm with index zero. At \(s=20\), the
estimate in Lemma~\ref{atb:seed} extends to \(H^2\) by density and
continuity. It gives injectivity, which, together with index zero, gives
surjectivity and a bounded inverse.
\end{proof}

\subsection{Analytic dependence and discreteness}

Fix the complex Sobolev spaces
\[
 \mathcal D=H^2(g_{20};S^2T^*M\otimes\mathbb C),\qquad
 \mathcal H=L^2(g_{20};S^2T^*M\otimes\mathbb C).
\]

\begin{lemma}\label{atb:analytic}
For \(j=0,1,2\), the \(H^j(g_s)\) and \(H^j(g_{20})\) norms on
symmetric two-tensors are equivalent, with constants uniform for \(s\)
in any compact subinterval of \((2,\infty)\). In these fixed spaces
the map \(s\mapsto L_s\) is real analytic in
\(\mathcal B(\mathcal D,\mathcal H)\).
\end{lemma}

\begin{proof}
In the end coframe \(dz/z,dy^i/z\), the coefficient matrix of \(g_s\)
is the matrix of \(z^2g_s\) in the ordinary coordinate coframe.
Equation~\eqref{atb:compact} gives uniform comparison of the tensor
norms and volume densities. In the compact region this follows from
smooth positive definiteness, using \eqref{atb:boltmetric} in Cartesian
bolt charts. For the higher norms let
\(C_s=\nabla^{g_s}-\nabla^{g_{20}}\). Writing \(\nabla^0=\nabla^{g_{20}}\),
we have
\[
 (C_s)^k{}_{ij}
 =\tfrac12 g_s^{k\ell}
   \bigl((\nabla^0_i g_s)_{j\ell}+(\nabla^0_j g_s)_{i\ell}
                       -(\nabla^0_\ell g_s)_{ij}\bigr).
\]
The rescaled charts used above give uniform bounds on \(C_s\) and
\(\nabla^0 C_s\). The difference of the first covariant derivatives
of a tensor is therefore bounded by a multiple of its norm, and the
difference of the second derivatives is bounded by a multiple of
the tensor and its first derivative. Applying this comparison in
both directions gives the asserted norm equivalence.

In the fixed end and compact coframes, the coefficient matrices of
\(g_s\) and their derivatives through order two extend holomorphically
in \(s\) to a common neighborhood of each \(s_0>2\), with uniform
bounds over a finite cover of \(\overline M\). Indeed the formulas
\eqref{atb:boltmetric} and \eqref{atb:compact} are rational in \(s\)
with removable singularities already resolved in the Cartesian bolt
charts. On a sufficiently small complex disc around \(s_0\), compactness
and positive definiteness at \(s_0\) also give uniformly bounded
inverse matrices. Express \(L_s\) in products of at most two of the
vector fields \(z\partial_z,z\partial_{y^i}\) on the end, and in
ordinary coordinate derivatives on the compact region. The coefficient
matrices are algebraic expressions in the metric, its inverse, and
these derivatives. The brackets of the end vector fields have constant
structure coefficients. After localization, the products of the fields
are bounded operators \(\mathcal D\to\mathcal H\), since the reference
connection coefficients and their first derivatives are bounded.
By Cauchy's estimate, the operator Taylor coefficients at \(s_0\)
satisfy
\[
 \frac1{j!}\|\partial_s^j L_{s_0}\|_{\mathcal B(\mathcal D,\mathcal H)}
 \le C R^{-j}
\]
for some \(R>0\). The resulting Taylor series converges to \(L_s\)
in operator norm near \(s_0\).
\end{proof}

We use the following one-parameter version of analytic Fredholm
theory. Its proof uses only finite-dimensional determinants and
therefore applies to the family on the fixed spaces above.

\begin{lemma}\label{atb:schur}
Let \(I\) be a connected open real interval and let
\(A:I\to\mathcal B(\mathcal H)\) be real analytic in operator norm.
Suppose each \(A(s)\) is Fredholm of index zero and \(A(s_1)\) is
invertible for some \(s_1\in I\). Then the set of noninvertible
parameters is relatively closed and discrete in \(I\).
\end{lemma}

\begin{proof}
At \(s_0\in I\), put \(K=\ker A(s_0)\), \(Y=\operatorname{Ran}A(s_0)\)
and \(C=Y^\perp\). The range \(Y\) is closed, and \(K,C\) have the same
finite dimension. In the splittings \(K\oplus K^\perp\) and \(C\oplus Y\)
of the domain and target write
\[
 A(s)=\begin{pmatrix}a(s)&b(s)\\c(s)&d(s)\end{pmatrix}.
\]
The block \(d(s_0):K^\perp\to Y\) is injective by the definition of
\(K\), and projecting any preimage of a vector in \(Y\) onto
\(K^\perp\) gives a preimage under \(d(s_0)\). The bounded inverse
theorem and a Neumann series give \(d(s)^{-1}\) analytic near \(s_0\).
Suppressing the parameter, one then has the factorization
\[
 \begin{pmatrix}1&-bd^{-1}\\0&1\end{pmatrix}
 A
 \begin{pmatrix}1&0\\-d^{-1}c&1\end{pmatrix}
 =
 \begin{pmatrix}a-bd^{-1}c&0\\0&d\end{pmatrix}.
\]
Thus, on a neighborhood of \(s_0\), failure of invertibility is
equivalent to the vanishing of the real analytic scalar determinant of
\(a-bd^{-1}c:K\to C\) in fixed bases. If \(K=C=0\), this determinant
is taken to be one.

Let \(O\subset I\) be the set of invertible parameters. It is open by
continuity and contains \(s_1\). If \(s_0\) lies in the relative
closure of \(O\), its local determinant has nonzero values arbitrarily
nearby. The zeros are then isolated, so \(O\) is dense in a neighborhood
of \(s_0\). The relative closure of \(O\) is both open and closed in
\(I\) and hence is \(I\). At every parameter, therefore, the local
determinant has isolated zeros and \(I\setminus O\) is relatively closed.
\end{proof}

By Lemmas~\ref{atb:fredholm} and \ref{atb:analytic},
\(\mathcal A(s)=L_sL_{20}^{-1}\) is a norm-real-analytic Fredholm
family of index zero on \(\mathcal H\) with \(\mathcal A(20)=\operatorname{Id}\).
Its failure of invertibility is equivalent by index zero to a nonzero
kernel of \(L_s\) on \(\mathcal D\). The norm equivalence and the
distributional domain identification make this exactly the condition
defining \(\mathcal Z\). Lemma~\ref{atb:schur} proves that \(\mathcal Z\)
is relatively closed and discrete. Such a set meets each compact
parameter subinterval in finitely many points.

\subsection{\texorpdfstring{An \(L^2\) Jacobi field at the fold}
                           {An L2 Jacobi field at the fold}}
\label{atb:fold}

Along this family the boundary class has the Berger representative
\(d\Omega^2+16n_s\eta^2\). The corresponding parameter satisfies
\[
 \frac{dn_s}{ds}=-\frac{s^2-4s+1}{6(s^2-1)^2},\qquad
  n_s''\big|_{s=s_*}=-\frac{\sqrt3}{3(s_*^2-1)^2}.
\]
Thus \(n_s\) attains a nondegenerate maximum at \(s_*\). By the
one-dimensional Morse lemma this is a fold of the boundary map
restricted to the family. In particular, the representative
\(\gamma_s\) is stationary at \(s_*\).
Write \(g_*=g_{s_*}\), \(A_*=A_{s_*}\), and use a dot to denote
differentiation at \(s_*\).
We have \(\dot N=0\). Differentiating \(Z_s(s)=0\) at \(s_*\) and
using \(\dot n=0\) gives
\(2s_*\dot M=Z_{s_*}'(s_*)=(s_*^2-1)/2\).
Thus \(\dot M=\sqrt3/2\) and \(\dot m=N_{s_*}\sqrt3/2\).
To form an \(L^2\) variation, use
\[
 x_s(\rho)=s+\rho^2-(s-s_*)\chi(\rho^2),\qquad
 r_s(\rho)=N_s x_s(\rho),
\]
where \(\chi\) is smooth, zero near the bolt and one for large argument.
The factor in square brackets in
\(\partial_\rho x_s=2\rho[1-(s-s_*)\chi'(\rho^2)]\) is positive for
\(s\) sufficiently close to \(s_*\), since \(\chi'\) is bounded.
Hence \(x_s\) maps \((0,\infty)\) diffeomorphically onto \((s,\infty)\).
Near zero we have \(x_s=s+\rho^2\), so this identification extends
smoothly over the bolt in the original Cartesian fiber coordinates.
Pullback by this identification gives a smooth Einstein family
\(\widetilde g_s\) on \(M\), with \(\widetilde g_{s_*}=g_*\).
On the end \(x_s=s_*+\rho^2\) is independent of \(s\), so \(\dot r=0\)
there because \(\dot N=0\).

Let \(k=\dot{\widetilde g}\). Differentiating at fixed \(r\) on the
end gives
\[
 \dot A=-\frac{2\dot m\,r}{r^2-N_{s_*}^2},\qquad
 k=-\frac{\dot A}{A_*^2}\,dr^2+4N_{s_*}^2\dot A\,\sigma_3^2 .
\]
The only nonzero orthonormal components are
\(k_{00}=-\dot A/A_*\) and \(k_{33}=\dot A/A_*\).
They are \(O(r^{-3})\), and their radial derivatives along the unit
vector \(\sqrt{A_*}\partial_r\) have the same decay, by these rational
formulas. The connection coefficients of the orthonormal frame are
bounded on the end. Thus \(|k|+|\nabla k|=O(r^{-3})\), and
\[
 \int_{r>R} (|k|^2+|\nabla k|^2)\,dV_{g_*}
 \le C\int_R^\infty r^{-6}r^2\,dr<\infty.
\]
Smoothness on the compact region now gives \(k\in H^1(g_*)\).
Differentiating the Einstein equation gives \(D(\Ric+3g)_{g_*}k=0\).

Set \(\beta_g h=\delta_g h+\tfrac12 d\tr_g h\) and
\((\delta_g^*v)_{ij}=\tfrac12(\nabla_iv_j+\nabla_jv_i)\).
At a normalized Einstein metric,
\begin{equation}\label{atb:gauge}
 D(\Ric+3g)_g h=\tfrac12 L_g h-\delta_g^*\beta_g h,\qquad
 \beta_g(2\delta_g^*v)=(\nabla^*\nabla+3)v.
\end{equation}
The first formula follows by differentiating the connection,
\(
 \dot\Gamma^p_{ij}
 =\tfrac12(\nabla_i h_j{}^p+\nabla_j h_i{}^p-\nabla^ph_{ij})
\),
and commuting derivatives in
\(\nabla_p\dot\Gamma^p_{ij}-\nabla_j\dot\Gamma^p_{ip}\).
In each divergence term the commutator contributes
\(\Ric_i{}^q h_{jq}-(\Rm h)_{ij}\), with \(i,j\) exchanged for the
other term. The Ricci contributions in \(D\Ric\) sum to \(-3h\),
which cancels the variation of \(3g\).
For the second identity,
\[
 \bigl(\beta_g(2\delta_g^*v)\bigr)_j
   =-\nabla^i\nabla_i v_j-\nabla^i\nabla_j v_i
      +\nabla_j\nabla^i v_i
   =(\nabla^*\nabla v)_j-\Ric_j{}^p v_p .
\]
The one-form operator \(P_1=\nabla^*\nabla+3\) has coercive form
\(\|\nabla v\|_2^2+3\|v\|_2^2\) on \(H^1\).
Since \(k\in H^1\), the source \(-\beta_{g_*}k\) belongs to \(L^2\)
and defines a bounded functional on \(H^1\). The Lax--Milgram
theorem gives a unique \(H^1\) weak solution of
\(P_1v=-\beta_{g_*}k\), and the one-form version of
\eqref{atb:regularity-estimate} promotes it to \(H^2\).
Local elliptic regularity gives smoothness. With \(V=v^{\sharp_{g_*}}\),
the \(L^2\) tensor
\[
 h=k+2\delta_{g_*}^*v=k+\mathcal L_Vg_*
\]
satisfies \(\beta_{g_*}h=0\). Pulling the Einstein equation back by
the local flow of \(V\) and differentiating gives
\(D(\Ric+3g)_{g_*}(\mathcal L_Vg_*)=0\). Thus \(L_{s_*}h=0\) by
\eqref{atb:gauge}.

The bolt \(B_0\) is a fixed surface of the isometric fiber circle
action. By uniqueness of geodesics, a geodesic initially tangent to
\(B_0\) is fixed by the action and remains in \(B_0\) locally.
Hence \(B_0\) is totally geodesic. For any smooth vector field \(W\)
the metric area variation on this closed minimal surface is
\[
 \tfrac12\int_{B_0}\tr_{TB_0}(\mathcal L_Wg_*)\,dA_{g_*}
 =\int_{B_0}\operatorname{div}_{B_0}(W^\top)\,dA_{g_*}=0 .
\]
The family identification fixes \(B_0\), and \eqref{atb:area} gives
\[
 \tfrac12\int_{B_0}\tr_{TB_0}k\,dA_{g_*}
 =\left.\frac{d}{ds}\operatorname{Area}_{\widetilde g_s}(B_0)\right|_{s=s_*}
 =\frac{2\pi}{3}.
\]
Consequently \(h\ne0\), so \(\dim\ker_{L^2(g_*)} L_{s_*}\ge1\).
Since \(\mathcal Z\) is relatively closed and discrete, an interval
centered at \(s_*\) meets \(\mathcal Z\) only at \(s_*\). This completes
the proof of Theorem~\ref{localtheorem}.

\section{Weak nondegeneracy of Poincar\'e--Einstein fillings}
\label{sec:weak-nondegeneracy}

We establish the linear surjectivity needed to vary the conformal infinity
of a smooth four-dimensional Poincar\'e--Einstein filling. The key step
is injectivity of the leading boundary coefficient on the \(L^2\)
kernel of the Bianchi-gauged linearized Einstein operator. The
corresponding global unique-continuation result is due to
Anderson--Herzlich \cite[Corollary~4.4]{AH} and Anderson
\cite[Proposition~3.1]{Anderson1}. We prove the smooth case by applying
Biquard's local theorem and continuing the resulting gauge field by
an analytic connection. The theorem of Cai--Galloway supplies the
required topology when a boundary component admits a representative
of nonnegative scalar curvature.

\subsection{The linearized operator and its boundary trace}

Let \(\Mbar\) be a compact connected smooth four-manifold with nonempty
boundary \(\Sigma\), and let \(M\) be its interior. Let \(g\) be a smooth
Poincar\'e--Einstein metric on \(M\). The conformal class of \((\rho^2g)|_{T\Sigma}\) is the conformal infinity.
For any smooth representative \(\gamma\) of this class, the geodesic
defining function \(x\) and its collar projection \(\pi\) give
\begin{equation}\label{eq:normalform}
 g=x^{-2}(d x^2+h(x)),\qquad h(0)=\gamma,\qquad h(x)=\gamma+O(x^2)
\end{equation}
by \cite[Lemmas~1 and~2]{MP}. Extend \(x\) positively to the interior.
For ordinary covariant two-tensors \(k\), one has
\(\lvert k\rvert_g=\lvert x^2k\rvert_{x^2g}\).

Use negative divergence, \((\delta_g k)_j=-\nabla^i k_{ij}\), and write
\(B_gk=\delta_gk+\tfrac12d\tr_gk\).
The formal adjoint of \(\delta_g\) is the symmetric gradient
\(\delta_g^*\), with \(\Lie_Xg=2\delta_g^*X^\flat\). In this section we use the normalization
$L=\frac12 L_g$, where $L_g$ is the operator
introduced in Section \ref{sect_PreL}. For \(\Ein(g)=\Ric_g+3g\), the standard linearization formula gives
\begin{equation}\label{eq:linearization}
 D\Ein_g(k)=Lk-\delta_g^*B_gk,\qquad
 L=\tfrac12\nabla^*\nabla-\mathring R_g
   =\tfrac12(\Delta_L+6),
\end{equation}
where \(\nabla^*\nabla\) is nonnegative, \(\mathring R_g(g)=\Ric_g\),
and \(\Delta_L\) is the Lichnerowicz Laplacian in this convention.
The operator \(L\) is formally self-adjoint. Set
\(\Ncal_g=\ker_{L^2(g)}L\), with the equation interpreted
distributionally. Its elements are smooth in the interior by elliptic
regularity.

We will use the conformal Ricci formula in the geodesic collar.
For a family of slice metrics \(f_x\), set \(\bar g_f=d x^2+f_x\).
Primes denote \(x\)-derivatives, with \(f'_x\) viewed as tangential.
Since \(|d x|_{\bar g_f}=1\) and
\(\operatorname{Hess}_{\bar g_f}x=\tfrac12 f'_x\), the formula is
\begin{equation}\label{eq:conformal-ricci}
 \Ein(x^{-2}\bar g_f)=\Ric_{\bar g_f}
     +x^{-1}f'_x+\frac{1}{2x}\tr_{f_x}(f'_x)\bar g_f .
\end{equation}
See \cite[Eq.~(3)]{MP} for the conformal change formula.

Write \(k\in x^\lambda\mathcal A\) if its coefficients in the coframe
\(\{d x/x,d y^i/x\}\) and all derivatives of those coefficients
under \(x\partial_x\) and \(\partial_{y^i}\) are \(O(x^\lambda)\).
We use \(\Gamma(S^2_0T^*\Sigma)\) for the smooth symmetric covariant
two-tensors on \(\Sigma\) that are trace-free with respect to \(\gamma\).

\begin{lemma}[Kernel asymptotics after Mazzeo--Pacard]
\label{lem:asymptotics}
Every \(\kappa\in\Ncal_g\) is polyhomogeneous in the rescaled bundle.
There is a unique
\(\kappa_{(3)}\in\Gamma(S^2_0T^*\Sigma)\) such that
\begin{equation}\label{eq:expansion}
 \kappa=x\,\pi^*\kappa_{(3)}+r,\qquad
 r\in x^{3+\sigma}\mathcal A\quad\text{for every }0<\sigma<1.
\end{equation}
In particular,
\(\kappa_{(3)}=0\) implies \(\kappa\in x^{7/2}\mathcal A\).
\end{lemma}

\begin{proof}
In the rescaled bundle, \(L^2(g)=x^{3/2}L_b^2\) with equivalent norms,
since the Riemannian density is \(x^{-3}\) times a smooth positive
\(b\)-density. Apply \cite[Proposition~5]{MP} to \(2L\), the operator denoted
\(L_g\) there, with weight \(3/2\). The expansion is polyhomogeneous
and satisfies \(|\kappa|_g=O(x^3)\), which excludes logarithmic terms
at exponent \(3\). By \cite[Proposition~3 and Eq.~(11)]{MP},
the indicial kernel at \(3\) consists of tangential trace-free tensors.
The positive indicial exponents are \(3,4,(3+\sqrt{33})/2\).
All exponents in the expansion belong to the nonnegative integer
shifts of these roots. Thus all terms beyond weight \(3\) have
exponent at least \(4\).
Terms \(x^4(\log x)^j\) lie in \(x^{3+\sigma}\mathcal A\) for each
\(\sigma<1\), so the conormal remainder has the stated weight. The factor
\(x\) in \eqref{eq:expansion} expresses the weight-\(3\) term as an
ordinary covariant tensor. Its coefficient is the boundary restriction
of \(x^{-1}\kappa\), which proves uniqueness.
\end{proof}

Define the boundary trace
\begin{equation}\label{eq:boundarymap}
 \Bcal_\gamma:\Ncal_g\longrightarrow\Gamma(S^2_0T^*\Sigma),
 \qquad \Bcal_\gamma\kappa=\kappa_{(3)}.
\end{equation}
If \(\widehat\gamma=e^{2\omega}\gamma\), the ratio of the two smooth
defining functions \(\widehat x/x\) extends smoothly. Its boundary
value is \(e^\omega\) by restricting the two compactified metrics.
Taking the tangential restriction of \(\widehat x^{-1}\kappa\) gives
\(\Bcal_{\widehat\gamma}\kappa=e^{-\omega}\Bcal_\gamma\kappa\).
We call \(g\) \emph{weakly nondegenerate} when \(\Bcal_\gamma\) is
injective, equivalently when every nonzero \(\kappa\in\Ncal_g\) pairs
nontrivially with some smooth trace-free boundary tensor. This
terminology is used here for the boundary-coefficient condition;
the boundary flux in \cite[Eq.~(19)]{MP} is the corresponding
pairing mechanism. Mazzeo--Pacard reserve \emph{nondegenerate} for
triviality of the \(L^2\) nullspace in \cite[Definition~3]{MP}.
Thus, in the present notation, nondegeneracy means
\(\Ncal_g=\{0\}\).

\subsection{The weighted kernel and the range}

Fix an integer \(m\ge 6\) and \(0<\alpha<1\). Denote by
\(\mathcal S_\delta^{m,\alpha}=x^\delta C^{m,\alpha}(M,g;S^2T^*M)\)
the weighted geometric H\"older space, with uniformly local norms.
Lee's Fredholm theorem \cite[Theorem~C and Proposition~D]{Lee},
applied to \(\Delta_L+6\), gives
\begin{equation}\label{eq:kernel}
 L:\mathcal S_\delta^{m,\alpha}\longrightarrow
        \mathcal S_\delta^{m-2,\alpha},\qquad
 \operatorname{ind} L=0,\qquad \ker L=\Ncal_g
 \quad (0<\delta<3).
\end{equation}
Indeed, the indicial radius is \(3/2\) and the center of the H\"older
weight interval is \(3/2\).

Let \(\Omega_\eps=\{x\ge\eps\}\), with outward unit normal
\(\nu=-x\partial_x\). The collar densities are
\(d V_g=x^{-4}d x\,d A_{h_x}\) and
\(d A_g|_{x=\eps}=\eps^{-3}d A_{h_\eps}\).
Lemma~\ref{lem:asymptotics} gives \(\kappa,\nabla\kappa=O(x^3)\)
in geometric norm and \(\lvert\kappa(\nu,\cdot)\rvert_g=O(x^{7/2})\).
For \(f\in\mathcal S_\delta^{m-2,\alpha}\) with \(\delta>0\),
the density \(\langle f,\kappa\rangle_gd V_g\) is integrable.
Green's formula on \(\Omega_\eps\), for
\(w\in\mathcal S_\delta^{m,\alpha}\), has boundary term
\[
 \frac12\int_{\partial\Omega_\eps}
 \bigl(\ip{w}{\nabla_\nu\kappa}_g-
             \ip{\nabla_\nu w}{\kappa}_g\bigr)d A_g=O(\eps^\delta).
\]
The range therefore annihilates \(\Ncal_g\). The integral defines
a bounded pairing on the weighted target by the estimate
\(|\langle f,\kappa\rangle_g|d V_g=O(x^{\delta-1})d x\,d A_{h_x}\)
on the collar. The annihilator has
codimension \(\dim\Ncal_g\) because the pairing restricts to the
nondegenerate \(L^2(g)\) inner product on \(\Ncal_g\).
By \eqref{eq:kernel},
\begin{equation}\label{eq:range}
 \im L=\ker Q,\qquad
 Q(f)(\kappa)=\int_M\ip{f}{\kappa}_g\,d V_g,\qquad
 Q:\mathcal S_\delta^{m-2,\alpha}\longrightarrow\Ncal_g^*.
\end{equation}

Every \(\kappa\in\Ncal_g\) is trace-free and divergence-free.
In fact, \(t=\tr_g\kappa\) satisfies \((\nabla^*\nabla+6)t=0\)
by \eqref{eq:linearization}. The linearized contracted Bianchi identity
and \(2B_g\delta_g^*=\nabla^*\nabla-\Ric_g\) on one-forms give
\((\nabla^*\nabla+3)B_g\kappa=0\). Pair each equation with its unknown
on \(\Omega_\eps\) and integrate by parts. For both equations the
boundary term tends to zero, since the unknown and its normal
derivative are \(O(x^3)\) in geometric norm by
Lemma~\ref{lem:asymptotics}. The resulting nonnegative energy
integrals give \(t=B_g\kappa=0\). In particular,
\begin{equation}\label{eq:TT}
 \tr_g\kappa=0,\qquad\delta_g\kappa=0,\qquad D\Ein_g(\kappa)=0.
\end{equation}

\subsection{Injectivity under the topological condition}

We first prove the continuation statement needed to pass from
Biquard's theorem on a collar to an identity on the filling.

\begin{lemma}[Continuation of an infinitesimal gauge field]
\label{lem:gauge-continuation}
Let \((N,g)\) be a connected real-analytic Riemannian manifold and
\(k\) a real-analytic symmetric two-tensor. Suppose a connected open
set \(U\subset N\) induces a surjection \(\pi_1(U)\to\pi_1(N)\).
Every smooth solution of \(\Lie_Xg=k\) on \(U\) extends uniquely to
a solution on \(N\).
\end{lemma}

\begin{proof}
Set \(u=X^\flat\), \(S=k/2\), and
\(A_{ij}=\nabla_i u_j-S_{ij}\), which is skew-symmetric. Use the
convention \([\nabla_i,\nabla_j]u_k=R_{ijk}{}^\ell u_\ell\).
Commuting derivatives gives
\(\nabla_iA_{jk}-\nabla_jA_{ik}
=R_{ijk}{}^\ell u_\ell-\nabla_iS_{jk}+\nabla_jS_{ik}\).
Taking the cyclic combination and using the first Bianchi identity
yields
\[
 \nabla_i u_j=A_{ij}+S_{ij},\qquad
 \nabla_i A_{jk}=-R_{jki}{}^\ell u_\ell+
                        \nabla_j S_{ik}-\nabla_k S_{ij}.
\]
These equations say that \((u,A,1)\) is parallel for the analytic
connection on \(T^*N\oplus\Lambda^2T^*N\oplus\mathbb R\) given by
\[
 (u,A,c)\longmapsto
 \bigl(\nabla_i u_j-A_{ij}-cS_{ij},\
       \nabla_i A_{jk}+R_{jki}{}^\ell u_\ell
          -c(\nabla_j S_{ik}-\nabla_k S_{ij}),\
       \partial_i c\bigr).
\]

A parallel germ extends throughout any convex analytic coordinate ball
containing its base point. Transport its value along coordinate
segments from the base point. Analytic dependence for the transport
equation makes the resulting section analytic. It agrees with the
germ near the base point, so its covariant derivative vanishes
throughout the ball by the analytic identity theorem. This extension
is unique by transport. A finite chain of such balls continues the
germ along any path. For an endpoint-fixed homotopy, subdivide its
parameter square so that each small rectangle maps into one of these
balls. The two continuations around each rectangle agree by uniqueness
of extension in the ball, so the continuation depends only on the
endpoint-fixed homotopy class of the path.

Every loop based in \(U\) is homotopic in \(N\) to a loop in \(U\).
Continuation along that loop fixes the germ, since the original
section is defined on \(U\). Thus continuation gives a single-valued
parallel section on \(N\) whose last component is \(1\). Symmetrizing
its first equation recovers \(\Lie_Xg=k\), with uniqueness following
from that of parallel continuation.
\end{proof}

\begin{proposition}\label{prop:injectivity}
Let \(g\) be a smooth four-dimensional Poincar\'e--Einstein metric.
Suppose \(\Sigma\) is connected and the inclusion induces a
surjection \(\pi_1(\Sigma)\to\pi_1(\Mbar)\). Then
\(\Bcal_\gamma\) is injective for every smooth representative
\(\gamma\) of the conformal infinity.
\end{proposition}

\begin{proof}
Suppose \(\Bcal_\gamma\kappa=0\). By \eqref{eq:expansion},
\(\kappa\in x^{7/2}\mathcal A\). We construct a gauge field on the
collar, with the integration constants chosen so that it decays.
In the product coordinates of \eqref{eq:normalform}, write
\(X=a\partial_x+b^i\partial_{y^i}\) and set
\begin{equation}\label{eq:gauge-field}
 \begin{split}
 a(x,y)&=\frac{x}{2}\int_0^x s\,\kappa_{xx}(s,y)\,d s,\\
 b^i(x,y)&=\int_0^x (h_s)^{ij}
       \bigl(s^2\kappa_{xj}(s,y)-\partial_j a(s,y)\bigr)\,d s .
 \end{split}
\end{equation}
Indeed, the normal and mixed components of \(\Lie_Xg\) are
\(2x^{-1}\partial_x(a/x)\) and
\(x^{-2}(\partial_i a+(h_x)_{ij}\partial_x b^j)\), respectively.
The integrals define a field on the entire collar using its product
structure. The ordinary components of \(\kappa\) are \(O(x^{3/2})\)
with conormal derivatives, so \(a,b^i=O(x^{9/2})\) with the same
derivative control. Consequently
\begin{equation}\label{eq:gauge-decay}
 \lvert X\rvert_g+\lvert\nabla X\rvert_g=O(x^{7/2}).
\end{equation}

The tensor \(q=\kappa-\Lie_Xg\) is in geodesic gauge
\(q(\partial_x,\cdot)=0\). Naturality of \(\Ein\) and \eqref{eq:TT}
give \(D\Ein_g(q)=0\). The integrals in \eqref{eq:gauge-field}
preserve the polyhomogeneous expansions and their conormal remainder
estimates, since the integrands have exponents greater than \(-1\).
Thus \(v=x^2q\) is a tangential polyhomogeneous tensor, and
\eqref{eq:gauge-decay} gives \(v=O(x^{7/2})\) with conormal derivatives.

We verify infinite-order vanishing directly for this polyhomogeneous
deformation. Linearize \eqref{eq:conformal-ricci} at \(f_x=h_x\)
in the direction \(v\). For \(\bar g_f\) the normal Ricci component is
\(-\tfrac12\tr_{f_x}(f''_x)+\tfrac14\tr((f_x^{-1}f'_x)^2)\).
The tangential Ricci component is
\(\Ric(f_x)-\tfrac12 f''_x\) plus terms quadratic in \(f'_x\).
Since \(h_x-\gamma=O(x^2)\), \(h'_x=O(x)\), and \(h''_x=O(1)\), the leading radial
terms in the normal and tangential equations are, respectively,
\[
 -\tfrac12\tr_\gamma v''+\tfrac{1}{2x}\tr_\gamma v',
 \qquad
 -\tfrac12 v''+x^{-1}v'+\tfrac{1}{2x}(\tr_\gamma v')\gamma .
\]
If \(x^\lambda(\log x)^J A\) were the term of highest log degree at
the first nonzero exponent, then \(\lambda>3\). All remaining
linearized terms are \(O(x^\lambda(1+|\log x|)^J)\). Indeed,
tangential differentiation preserves the \(x\)-order, and
the lower-order terms are contractions of \(D\Ric(h_x)[v]\),
\(h'v'\), \(h'h'v\), \(h''v\), and the terms arising from
\[
 D(\tr_f f')_h[v]=\tr_h v'-\langle v,h'\rangle_h.
\]
In particular, \(x^{-1}\langle v,h'\rangle_h\) and
\(x^{-1}(\tr_h h')v\) have the asserted order. Replacing \(h_x\)
by \(\gamma\) in the coefficients of the leading radial terms
also incurs errors of that order, since \(h_x-\gamma=O(x^2)\).
Thus none of these terms contributes at exponent \(\lambda-2\). Comparing the coefficients of \(x^{\lambda-2}(\log x)^J\) gives
\[
 -\tfrac12\lambda(\lambda-2)\tr_\gamma A=0,\qquad
 -\tfrac12\lambda(\lambda-3)A+
            \tfrac12\lambda(\tr_\gamma A)\gamma=0 .
\]
It follows that \(A=0\), a contradiction. Therefore every coefficient
vanishes. The conormal remainder estimates give vanishing to
arbitrary order after ordinary differentiation as well, since each
ordinary \(x\)-derivative costs at most one power of \(x\).
In particular, \(|q|_g=o(x^3)\). Applying Biquard's infinitesimal
unique-continuation theorem \cite[Theorem~2]{Biquard1} in
geodesic gauge gives \(q=0\) on a smaller collar \(U\).

Einstein metrics are analytic in interior harmonic coordinates
\cite[Theorem~5.2]{DK}. In these coordinates the elliptic operator \(L\)
has analytic coefficients, so \(\kappa\) is analytic by analytic
elliptic regularity \cite{MN}. The transitions between these
harmonic charts are analytic by the same regularity theorem applied
to the harmonic coordinate functions. The collar \(U\) is connected and
\(\pi_1(U)\to\pi_1(M)\) is surjective, because \(\Mbar\) is homotopy
equivalent to its interior by pushing in a collar. Apply
Lemma~\ref{lem:gauge-continuation} to extend the particular collar
field \(X\), retaining \(\kappa=\Lie_Xg\) and \eqref{eq:gauge-decay}.
Using \(\delta_g\kappa=0\), integrate by parts to obtain
\[
 \int_{\Omega_\eps}|\kappa|_g^2\,d V_g
 =2\int_{\Omega_\eps}\ip{\kappa}{\delta_g^*X^\flat}_g\,d V_g
 =2\int_{\partial\Omega_\eps}\kappa(\nu,X)\,d A_g
 =O(\eps^4).
\]
Letting \(\eps\downarrow0\) gives \(\kappa=0\).
\end{proof}

\begin{proof}[Proof of Theorem~\ref{thm:main4}]
Cai--Galloway \cite[Theorem~1(a), (c)]{CaiG} gives connectedness and
surjectivity of the fundamental-group map. Its Ricci bound and
decay assumption hold identically for \(\Ric_g=-3g\).
Proposition~\ref{prop:injectivity} then gives weak nondegeneracy.
By Lemma~\ref{lem:asymptotics}, \(|\kappa|_g=o(x^3)\)
is equivalent to \(\Bcal_\gamma\kappa=0\).

\end{proof}

\begin{corollary}\label{cor:spherical-weak}
A smooth Poincar\'e--Einstein filling of \((S^3,[\gamma])\) with
\(Y(S^3,[\gamma])\ge0\) is weakly nondegenerate and has simply connected
compactification.
\end{corollary}

\begin{proof}
Apply Theorem~\ref{thm:main4} and use \(\pi_1(S^3)=0\).
\end{proof}

\subsection{Surjectivity with variable conformal infinity}
\label{sec:pairing}

Fix \(0<\delta\le 2\). For \(\eta\in\Gamma(S^2_0T^*\Sigma)\), set
\(e(\eta)=\chi x^{-2}\pi^*\eta\), where \(\chi\) is supported in the
collar and equal to \(1\) near infinity. The curve
\(\gamma_s=\gamma(e^{s\gamma^{-1}\eta}\,\cdot,\cdot)\) represents the
boundary variation and preserves the boundary volume density.
Set \(T_s=g+\chi x^{-2}\pi^*(\gamma_s-\gamma)\).
For the Bianchi-gauged family
\[
 \mathcal G(s,w)=\Ein(T_s+w)+\delta^*_{T_s+w}B_{T_s}(T_s+w),
\]
the derivative in \(w\) at \((0,0)\) is \(L\), and
\(\partial_s\mathcal G(0,0)=P\eta:=D\Ein_g(e(\eta))\) since
\(B_{T_s}(T_s)=0\) for all \(s\).
Near infinity, apply \eqref{eq:conformal-ricci} with
\(f_x=h_x+\gamma_s-\gamma\). Since \(f'_x=O(x)\) smoothly up to
the boundary, \(\Ein(T_s)\) has smooth ordinary components there,
jointly in \(s\). Differentiation and conversion to the rescaled
coframe give \(P\eta\in\mathcal S_2^{m-2,\alpha}
\subseteq\mathcal S_\delta^{m-2,\alpha}\).

\begin{proposition}[Boundary pairing]\label{prop:pairing}
For every smooth trace-free boundary tensor \(\eta\) and every
\(\kappa\in\Ncal_g\), one has
\begin{equation}\label{eq:pairing}
 Q(P\eta)(\kappa)
 =-\frac32\int_\Sigma\ip{\eta}{\Bcal_\gamma\kappa}_\gamma\,d A_\gamma .
\end{equation}
If \(e(\eta)\) is changed by a tensor in \(\mathcal S_\delta^{m,\alpha}\),
the class of \(P\eta\) modulo \(\im L\) is unchanged.
\end{proposition}

\begin{proof}
The pairing is the normalized form of the flux in
\cite[Eqs.~(18)--(19)]{MP}, also obtained for ball fillings in
\cite[Proposition~8.4(iii)]{MWYZ}. For the moving reference metric,
write \(e=e(\eta)\) and use \eqref{eq:linearization} and
\eqref{eq:TT}. Integration by parts on \(\Omega_\eps\) gives
\begin{equation}\label{eq:flux}
 \int_{\Omega_\eps}\ip{P\eta}{\kappa}_g\,d V_g
 =\int_{\partial\Omega_\eps}
 \left(\tfrac12\ip{e}{\nabla_\nu\kappa}_g
       -\tfrac12\ip{\nabla_\nu e}{\kappa}_g
       -\ip{B_ge}{\kappa(\nu,\cdot)}_g\right)d A_g .
\end{equation}
The third sign follows from negative divergence, for which the
boundary term in integrating \(\ip{\delta_g^*\omega}{\kappa}_g\)
is \(+\kappa(\nu,\omega^\sharp)\).

The mixed Christoffel symbols are
\(\Gamma^j_{xi}=-x^{-1}\delta_i^j+\tfrac12 h_x^{j\ell}(h'_x)_{\ell i}\).
For a fixed boundary tensor \(A\), this gives
\(\nabla_\nu(x^{p-2}\pi^*A)=-p x^{p-2}\pi^*A\) up to an error
of \(O(x^{p+2})\) in \(g\)-norm. Apply it with \(p=3\) to the
leading term of \(\kappa\) and with \(p=0\) to \(e\) near infinity.
The conormal estimate on the remainder in \eqref{eq:expansion}
also controls its normal derivative. Using \(h_x=\gamma+O(x^2)\)
to contract tangential indices, we obtain
\[
 \ip{e}{\nabla_\nu\kappa}_g
   =-3x^3\ip{\eta}{\kappa_{(3)}}_\gamma+O(x^{7/2}),\qquad
 |\nabla_\nu e|_g=O(x^2).
\]
The rescaled coefficients of \(e\) have bounded geometric
derivatives, so \(|B_ge|_g=O(1)\). Since
\(|\kappa(\nu,\cdot)|_g=O(x^{7/2})\), the second and third
integrals on the right of \eqref{eq:flux} are \(O(\eps^2)\) and
\(O(\eps^{1/2})\), respectively. Use
\(d A_g|_{x=\eps}=\eps^{-3}d A_{h_\eps}\) in the first
integral and let \(\eps\downarrow0\) to obtain \eqref{eq:pairing}.

For a change \(e\mapsto e+v\) with \(v\in\mathcal S_\delta^{m,\alpha}\),
the difference is \(D\Ein_g(v)\in\mathcal S_\delta^{m-2,\alpha}\)
by \eqref{eq:linearization}. The same boundary formula with
\(v\) in place of \(e\) tends to zero because
\(|v|_g+|\nabla v|_g=O(x^\delta)\) and
\(|\kappa|_g+|\nabla\kappa|_g=O(x^3)\). Equation~\eqref{eq:range}
then shows that \(D\Ein_g(v)\) belongs to \(\im L\).
\end{proof}

The right side of \eqref{eq:pairing} is conformally invariant.
For \(\widehat\gamma=e^{2\omega}\gamma\), the corresponding variation
is \(\widehat\eta=e^{2\omega}\eta\), and
\(\Bcal_{\widehat\gamma}\kappa=e^{-\omega}\Bcal_\gamma\kappa\).
Together with the two inverse metrics in the tensor contraction
and the boundary density \(e^{3\omega}d A_\gamma\), the factors
cancel.

\begin{proposition}[The coupled linearized operator]
\label{prop:surjectivity}
Set \(E=\Bcal_\gamma(\Ncal_g)\) and \(K=\ker\Bcal_\gamma\), and
let \(K^\circ\subset\Ncal_g^*\) be the annihilator of \(K\).
The map
\begin{equation}\label{eq:surjDG}
 \mathcal D(\eta,w)=P\eta+Lw,\qquad
 \Gamma(S^2_0T^*\Sigma)\oplus\mathcal S_\delta^{m,\alpha}\longrightarrow
             \mathcal S_\delta^{m-2,\alpha}
\end{equation}
has closed image \(Q^{-1}(K^\circ)\) of codimension \(\dim K\).
In particular, it is surjective exactly when \(g\) is weakly
nondegenerate. In that case \(E\) has dimension \(\dim\Ncal_g\),
and the restriction \(\mathcal D|_{E\oplus W}\) is a bounded
linear isomorphism for any closed complement \(W\) of \(\Ncal_g\)
in \(\mathcal S_\delta^{m,\alpha}\).
\end{proposition}

\begin{proof}
Equation~\eqref{eq:pairing} implies \(QP(\eta)\in K^\circ\) for
every \(\eta\). Since \(\Bcal_\gamma\) identifies \(\Ncal_g/K\)
with \(E\), the positive definite \(L^2(\gamma)\) Gram form on \(E\)
makes \(QP|_E\) an isomorphism onto \(K^\circ\).
For \(f\in Q^{-1}(K^\circ)\), choose the unique
\(\eta\in E\) with \(QP\eta=Qf\), then solve \(Lw=f-P\eta\)
by \eqref{eq:range}. This proves the image formula and the codimension
claim, since \(Q\) is continuous and surjective.

If \(K=0\), restricting \(w\) to \(W\) makes the decomposition
unique by \eqref{eq:kernel}. For example, \(W\) can be taken to be
the tensors whose \(g\)-integral pairing with \(\Ncal_g\) vanishes.
That pairing is continuous even for \(\delta\le 3/2\), by the same
integrability estimate used for \(Q\). Its restriction to \(\Ncal_g\)
is a positive definite Gram form, so it defines a bounded projection
onto \(\Ncal_g\) with kernel \(W\). Since \(E\) is finite dimensional,
the bounded inverse theorem gives the asserted isomorphism.
\end{proof}

Proposition~\ref{prop:surjectivity} gives a finite-dimensional
realization of the linear surjectivity used in the deformation
arguments of \cite[Theorem~4.1]{Anderson1} and
\cite[Proposition~6]{MP}. In particular, it supplies a bounded right
inverse for the coupled linearized operator under the hypotheses of
Theorem~\ref{thm:main4}.

\bigskip
\noindent
{\small
\textsc{Gang Li, School of Mathematics, Shandong University,
Jinan, Shandong Province, China}

\medskip
\noindent
\textit{Email address: }
\href{mailto:runxing3@gmail.com}{\texttt{runxing3@gmail.com}}
}

\end{document}